\documentclass{amsart}
\usepackage{url}

\usepackage{xcolor}
\usepackage{amsmath}
\usepackage{amssymb}
\usepackage{tikz}
\usetikzlibrary{calc,arrows.meta}
\newtheorem{thm}{Theorem}[section]
\newtheorem{prop}[thm]{Proposition}
\newtheorem{lem}[thm]{Lemma}
\newtheorem{cor}[thm]{Corollary}

\newtheorem{conj}[thm]{Conjecture} 
\theoremstyle{definition}
\newtheorem{definition}[thm]{Definition}

\theoremstyle{remark}

\newtheorem{remark}[thm]{Remark}
\numberwithin{equation}{section}
\newcommand{\ip}[2]{\left\langle {#1} , {#2} \right\rangle} 
\newcommand{\norm}[1]{\left\lVert #1 \right\rVert} 
\newcommand{\s}[3]{\sum_{n=#1}^{#2}#3} 
\newcommand{\R}{\mathbb{R}} 
\newcommand{\N}{\mathbb{N}} 
\newcommand{\C}{\mathbb{C}} 

\newcommand{\tr}{\text{tr}} 

\newcommand{\ind}{\mathbf{1}} 

\DeclareMathOperator{\dist}{dist} 

\begin{document}


\title[Plunge-profile]{On Uniform Plunge Profiles for Time-Frequency Localization Operators}


\author{Trevor Camper}
\address{Department of Mathematics, Dartmouth College,
Hanover, NH}
\email{trevor.camper@dartmouth.edu}


 \author{Shuang Guan}
 \address{School of Mathematics, Georgia Institute of Technology,
Atlanta, GA}
 \email{sguan7@gatech.edu}



\begin{abstract}
       In this paper, we discuss a recent conjecture of Halvdansson that the eigenvalues of time-frequency localization operators with Gaussian window on the dilates $R\Omega$ of a compact set $\Omega$ follow an explicit $\operatorname{erfc}$ profile across the plunge region, uniformly in the index and with an error of order $1/R$. We show that this rate fails: there are compact, regular closed sets with maximally Ahlfors regular boundary for which the error is at least $c/\sqrt{R\log R}$, and within this class the error can tend to zero arbitrarily slowly. We also show the profile itself remains correct for these sets. More generally, we show the convergence to the profile is equivalent to two-term asymptotics of the eigenvalue counting function and to a two-term Szeg\H{o} formula for a restricted class of test functions. Together with a theorem of Oldfield, this yields the profile for sets with $C^2$ boundary. Finally, in a general semi-classical setting, we prove a uniform eigenvalue estimate for Toeplitz operators whose symbols have a continuous decreasing rearrangement.
\end{abstract}


\maketitle






\section{Introduction}
For a window $\varphi\in L^2(\R^d)$ with $\|\varphi\|_2=1$, the short-time Fourier transform (STFT) of $f\in L^2(\R^d)$ at $z=(x,\omega)\in\R^{2d}$ is
\[
V_\varphi f(x,\omega):=\langle f,\pi(x,\omega)\varphi\rangle_{L^2(\R^d)}=\int_{\R^d}f(t)\,\overline{\varphi(t-x)}\,e^{-2\pi i\omega\cdot t}\,dt,
\]
where $\pi(x,\omega)h(t):=e^{2\pi i\omega\cdot t}h(t-x)$ is a time-frequency shift \cite{grochenig2013foundations}. Since $V_\varphi:L^2(\R^d)\to L^2(\R^{2d})$ is an isometry, any non-negative symbol $\sigma\in L^1(\R^{2d})\cap L^\infty(\R^{2d})$ defines a positive trace-class \emph{time-frequency localization} (or \emph{anti-Wick}) operator $A^\varphi_\sigma:=V_\varphi^*\sigma V_\varphi$ on $L^2(\R^d)$ \cite{BZ71,daubechies1988time}, which satisfies $0\le A^\varphi_\sigma\le\|\sigma\|_\infty I$ and $\operatorname{tr}A^\varphi_\sigma=\|\sigma\|_1$. When $\sigma=\mathbf 1_\Omega$ is the indicator function of a set $\Omega\subset\R^{2d}$ of finite measure, we write $A_\Omega$; this operator keeps the part of the time-frequency content of a signal that lies in $\Omega$. Its eigenvalues
\[
1\ge\lambda_1(A_\Omega)\ge\lambda_2(A_\Omega)\ge\dots>0
\]
sum to $|\Omega|$, and they measure how many orthogonal signals can be concentrated in $\Omega$.

The distribution of these eigenvalues for large domains is a classical subject \cite{AbreuGrochenigRomero2016,daubechies1988time,DMFN02,FN01,Kulikov2024,landau1962prolate}. For the dilates $R\Omega$ of a fixed set one expects three regimes: about $R^{2d}|\Omega|$ eigenvalues close to $1$, a \emph{plunge region} in which the eigenvalues drop from $1$ to $0$, and a tail of eigenvalues close to $0$. This picture goes back to the work of Landau, Pollak, Slepian and Widom \cite{landau1962prolate,landau1980eigenvalue}. For localization operators, the first-order statement is the Szeg\H{o}-type theorem of Feichtinger and Nowak \cite{FN01}, and the number of eigenvalues in the plunge region is known to be at most of the order of the measure of the boundary of $R\Omega$ \cite{DMFN02,MarcecaRomero2023}. A two-term Szeg\H{o} theorem for smooth domains was obtained by Oldfield \cite{oldfield2015two}.

These results count the eigenvalues in the plunge region, but they do not describe its shape. In this direction, Halvdansson \cite{halvdansson2025empirical} recently considered $d=1$ and the Gaussian window $\varphi(t)=2^{1/4}e^{-\pi t^2}$, which is the setting of this paper from now on. He proved that for a disk $\Omega$ the eigenvalues follow an explicit profile,
\begin{equation}\label{eq:intro-profile}
\lambda_k(A_{R\Omega})=\frac12\operatorname{erfc}\Bigl(\sqrt{2\pi}\,\frac{k-R^2|\Omega|}{R\,|\partial\Omega|}\Bigr)+O\Bigl(\frac1R\Bigr),
\end{equation}
where $|\partial\Omega|$ is the length of the boundary, and he extended this to rotationally invariant sets with finitely many components. Supported by numerical experiments, he conjectured that the same holds in general.

\begin{conj}[{\cite[Conj.~2.6]{halvdansson2025empirical}}]\label{conj}
Let $\Omega\subset\R^2$ be compact with $|\Omega|>0$ and $0<|\partial\Omega|<\infty$. Then there are constants $C,R_0>0$ such that
\[
\delta_R(\Omega):=\sup_{k\ge1}\Bigl|\lambda_k(A_{R\Omega})-\frac12\operatorname{erfc}\Bigl(\sqrt{2\pi}\,\frac{k-R^2|\Omega|}{R\,|\partial\Omega|}\Bigr)\Bigr|\le\frac CR\qquad\text{for all }R\ge R_0 .
\]
\end{conj}
In \cite{halvdansson2025empirical}, it is suggested that some regularity of the boundary may be needed, for instance, $\partial\Omega$ being maximally Ahlfors regular (Definition~\ref{def:ahlfors}). The conjecture contains two assertions of different strength: the eigenvalues follow the $\operatorname{erfc}$ profile, that is, $\delta_R(\Omega)\to0$, and they decay at the rate $1/R$. The purpose of this paper is to separate the two. We show that the rate fails, even for regular closed sets with maximally Ahlfors regular boundary, and that no other rate can replace it. We also show that the profile itself is a consequence of two-term trace asymptotics, and we prove a uniform eigenvalue estimate of the same type for continuous symbols in the general semi-classical setting of \cite{camperhardytype,camper2024semi} which includes localization operators on the Paley-Wiener spaces $PW_{\alpha}(\mathbb{R})$ and Toeplitz operators on the Bergman spaces $A^{2}_{\alpha}(\mathbb{D})$.
 
\subsection*{Plunge Region Decay Rate} Our counterexamples are the sets $K_r$ of Definition~\ref{def:K}. They consist of closed disks of radii $r_1\ge r_2\ge\dots$ on the real axis, which accumulate at one point and whose gaps are comparable to their radii. The length of $\partial K_r$ is $2\pi\sum_jr_j<\infty$.

\begin{thm}\label{thm:intro-rate}
\begin{enumerate}
\item[(1)] For $r_j=(j+1)^{-2}$ the set $K_r$ is compact and regular closed, it has maximally Ahlfors regular boundary, and there is $c>0$ such that
\[
\delta_R(K_r)\ge\frac{c}{\sqrt{R\log R}}
\]
for all sufficiently large $R$. In particular, Conjecture~\ref{conj} fails for $K_r$.
\item[(2)] For every function $\varepsilon(R)\to0$ there is a sequence $r$ such that $K_r$ is compact and regular closed, has maximally Ahlfors regular boundary, and satisfies $\delta_R(K_r)\ge\varepsilon(R)$ for all sufficiently large $R$.
\item[(3)] Nevertheless, $\delta_R(K_r)\to0$ as $R\to\infty$ for every such set $K_r$.
\end{enumerate}
\end{thm}

\subsection*{Plunge Region Profile}
Our second result explains why the profile, without a rate, is robust. Let $N_R(\delta)$ be the number of eigenvalues of $A_{R\Omega}$ that exceed $\delta$. In Theorem~\ref{equivalent_to_conjecture} we show that the following three statements are equivalent:
\begin{enumerate}
\item[(i)] $\delta_R(\Omega)\to0$ as $R\to\infty$;
\item[(ii)] $N_R(\delta)=|\Omega|R^2+|\partial\Omega|\,\dfrac{\operatorname{erfc}^{-1}(2\delta)}{\sqrt{2\pi}}\,R+o(R)$ for every $\delta\in(0,1)$;
\item[(iii)] a two-term Szeg\H{o} asymptotic formula for $\operatorname{tr}f(A_{R\Omega})$ holds for all test functions $f\in C^1[0,1]$ with $f(0) =0$ whose derivative has compact support in $(0,1)$.
\end{enumerate}
Combined with Oldfield's two-term theorem \cite{oldfield2015two}, it yields the profile for smooth domains.

\begin{thm}\label{thm:intro-profile}
Let $\Omega\subset\R^2$ be compact with $C^2$ boundary. Then $\delta_R(\Omega)\to0$ as $R\to\infty$.
\end{thm}

Thus, the profile in Conjecture~\ref{conj} is correct for smooth domains; Theorem~\ref{thm:intro-profile} gives no information on the rate.

\subsection*{Continuous symbols} In Section~\ref{sec:uniform} we leave the time-frequency plane and consider Toeplitz operators $T^\alpha_\sigma$ on a family of Hilbert spaces $\mathcal H_\alpha$ with continuous Parseval frames indexed by a measure space $(X,\nu_\alpha)$, $d\nu_\alpha=c(\alpha)\,d\nu$, in the semi-classical setting of \cite{camperhardytype,camper2024semi}. This setting covers, for instance, localization operators with general windows and Toeplitz operators on weighted Bergman spaces. For symbols whose decreasing rearrangement $\sigma^*$ is continuous, there is no plunge region to resolve, and the eigenvalues follow $\sigma^*$ itself.

\begin{thm}\label{thm:intro-uniform}
Let $\sigma\in L^1(X,\nu)\cap L^\infty(X,\nu)$ be non-negative, and suppose that its decreasing rearrangement $\sigma^*$ with respect to $\nu$ is continuous on $[0,\infty)$. Under the localization assumptions of Section~\ref{sec:uniform},
\[
\sup_{k\ge1}\Bigl|\lambda_k\bigl(T^\alpha_\sigma\bigr)-\sigma^*\Bigl(\frac{k}{c(\alpha)}\Bigr)\Bigr|\to0\qquad\text{as }\alpha\to\infty .
\]
\end{thm}

The proof rests on the Berezin--Lieb inequalities \cite{BZ71} and on the convergence of the Berezin transform of $\sigma$ in $L^1$. For an indicator function, $\sigma^*$ has a jump, and Theorem~\ref{thm:intro-uniform} does not apply: the eigenvalues near the jump are exactly the plunge region, and their description requires the second-order information discussed above.


\subsection*{Organization} Section~\ref{sec:prelim} collects the facts on localization operators, Toeplitz operators on the Fock space, and traces of functions of them. Section 3 contains the counterexamples, the equivalence theorem and the proof of Theorem~\ref{thm:intro-profile}. Section~\ref{sec:uniform} treats continuous symbols in the semi-classical setting.

\subsection*{Acknowledgments}
T.C. is supported as a Postdoctoral Scholar under Vannevar Bush Faculty Fellowship grant N00014-21-1-2946. The authors would like to thank Prof. Alex Sobolev and James P. Oldfield for pointing us to the results in \cite{OldfieldDis2015}. 
\subsection*{Use of AI}
Claude Opus 5.5 was used during the development of the counterexample, combining input
from this model with the authors’ previous research on these topics and their earlier attempts to prove the theorems. This produced the counterexample listed in Theorem 1.2 (1). The authors then realized that this counterexample can be extended as in Theorem 1.2 (2). All mathematical arguments were developed, verified, and written by the authors, who take full responsibility for the content of this manuscript. The authors also used AI tools (ChatGPT 6.2 Astra, OpenAI) to assist in generating the TikZ code for the figures in the paper. 

\section{Preliminaries}\label{sec:prelim}
\subsection{Time-Frequency Localization Operator}\label{ss:loc}
Throughout, $d=1$ and $\varphi(t)=2^{1/4}e^{-\pi t^{2}}$ is the Gaussian window of the introduction. For $f \in L^2(\R)$, the \emph{short-time Fourier transform (STFT)} with window function $\varphi$ is
\begin{equation*}
    V_\varphi f(x,\omega) = \int_\R f(t)\overline{\varphi(t-x)} e^{-2\pi i \omega t} dt
\end{equation*}

\begin{definition}\label{def:loc}
For a measurable set $\Omega\subset\R^2$ with $|\Omega|<\infty$, the \emph{time--frequency
localization operator} with symbol $\ind_\Omega$ is
\[
A_\Omega^{\varphi}:=V_\varphi^*\,\ind_\Omega\,V_\varphi:L^2(\R)\to L^2(\R),
\]
where $\ind_\Omega$ acts on $L^2(\R^2)$ by multiplication. When not ambiguous, we will drop $\varphi$ and denote $A_{\Omega}^{\varphi}=A_{\Omega}$.   
\end{definition}

These operators were introduced by Daubechies \cite{daubechies1988time} for general windows and symbols; they
are also called time-frequency concentration operators \cite{MarcecaRomero2023} or anti-Wick operators. Alternatively, these operators can be written in a weak sense as 
\begin{align*}
    A_{\Omega}f=\int_{\Omega}\ip{f}{\pi(x,\omega)\varphi}\pi(x,\omega)\varphi dxd\omega,
\end{align*}
where $\pi(x,\omega)=M_{\omega}T_{x}$ is the time-frequency shift, with $T_{x}h(t)=h(t-x)$ and $M_{\omega}h(t)=e^{2\pi i\omega t}h(t)$. When not ambiguous, we write $z=(x,\omega)$ and $\pi(x,\omega)=\pi(z)$. In particular, $V_{\varphi}f(z)=\ip{f}{\pi(z)\varphi}$ and $\ip{A_{\Omega}f}{f}=\int_{\Omega}|V_{\varphi}f(z)|^{2}dz$.

For our main results, we will require a few lemmas concerning the traces of operators. The first will collect several facts about $A_{\Omega}$.  
\begin{prop}\label{prop:loc}
Let $\Omega,\Omega'\subset\R^2$ be measurable with finite measure.
\begin{enumerate}
\item $0\le A_\Omega\le I$. $A_\Omega$ depends on $\Omega$ only up to null sets, $A_\Omega\le A_{\Omega'}$
 if $\Omega\subset \Omega'$, and $A_{\Omega\cup \Omega'}=A_\Omega+A_{\Omega'}$ if $\Omega\cap \Omega'=\emptyset$.
\item $A_\Omega$ is trace class and $\tr A_\Omega=|\Omega|$.
\item With $\dist(\Omega,\Omega'):=\inf\{|\lambda-\mu|:\lambda\in\Omega,\ \mu\in\Omega'\}$,
\begin{align*}
\tr(A_\Omega A_{\Omega'})&=\int_\Omega\int_{\Omega'}|V_\varphi\varphi(\lambda-\mu)|^2\,d\mu\,d\lambda
 =\int_\Omega\int_{\Omega'}e^{-\pi|\lambda-\mu|^2}\,d\mu\,d\lambda\\
 &\le\min\{|\Omega|,|\Omega'|\}\,e^{-\pi\dist(\Omega,\Omega')^{2}}.
\end{align*}
\item $\pi(\mu)A_\Omega\pi(\mu)^*=A_{\Omega+\mu}$ for every $\mu\in\R^2$.
\item $\operatorname{tr}\left(A_{\Omega}-A_{\Omega}^{2}\right)=\int_{\Omega}\int_{\Omega^{c}}e^{-\pi|\lambda-\mu|^{2}}d\mu d\lambda$. 
\end{enumerate}
\end{prop}
The proof of Proposition \ref{prop:loc} is standard, following from properties of STFT and trace class operators. See \cite{grochenig2013foundations,Z12} for references. The next lemma is essentially Jensen's inequality for spectral measures. 

\begin{lem}\label{lem:trace_jensen}
    Let $\mathcal{H}$ be an infinite-dimensional Hilbert space, and let $A:\mathcal{H}\to\mathcal{H}$ be bounded, positive, and trace class such that $\sigma(A)\subset [0,1]$. Let $\{e_{n}\}$ be an ONB for $\mathcal{H}$ and suppose $\psi:\R\to\R$ is convex with $\psi(0)=0$. Then, $\psi(A)$ is trace class and
    \begin{align*}
        \sum_{n=1}^{\infty}\psi\left(\ip{Ae_{n}}{e_{n}}\right)\leq\text{tr}\left(\psi(A)\right).
    \end{align*}
    Furthermore, the sum on the left converges absolutely. 
\end{lem}
\begin{proof}
    Let $E:\mathcal{B}(\R)\to B(\mathcal{H})$ be the POVM associated to $A$ and let $E_{n}$ denote the measure obtained from $E$ by inner product with $e_{n}$. Since $\{e_{n}\}$ is an ONB, $E_{n}$ is a probability measure. The inequality then follows by an application of Jensen's inequality and the definition of the trace. To prove that $\psi(A)$ is trace class, note that since $\psi(0)=0$ and $\psi$ is convex we have for any $x,t\in[0,1]$
    \begin{align*}
        \psi(tx)\leq t\psi(x).
    \end{align*}
    Letting $x=1$, we obtain that $\psi(t)\leq\psi(1)t$. Since $A$ is positive and trace class, it has eigenvalues $\lambda_{k}(A)$. By the Borel functional calculus, 
    \begin{align*}
        \text{tr}\left(|\psi(A)|\right)=\sum_{k=1}^{\infty}|\psi(\lambda_{k}(A))|\leq\psi(1)\sum_{k=1}^{\infty}\lambda_{k}(A)<\infty. 
    \end{align*}
\end{proof}
The main step in the proof of Theorem \ref{thm:intro-rate} will involve a decoupling of the closed disks that form $K_{r}$. With this in mind, we require the following lemma. 
\begin{lem}\label{lem:toep_trace_jensen}
Let $E\subset\mathbb{R}^{2}$ be measurable with $|E|<\infty$, and let $E=\bigcup_nE_n$ with pairwise disjoint measurable sets $E_n$. If $\phi:\mathbb R\to\mathbb R$ is continuous and convex with $\phi(0)=0$, then the series below converges absolutely and
\[
\sum_n\operatorname{tr}\phi(A_{E_n})\le\operatorname{tr}\phi(A_E).
\]
\end{lem}

\begin{proof}
The proof of this result follows from a combination of Proposition 15 of \cite{brown1990jensen} in the convex case: 
\begin{align*}
    \operatorname{tr}\left(\psi\left(A_{E_{1}}\right)\right)+\operatorname{tr}\left(\psi\left(A_{E\setminus E_{1}}\right)\right)\leq\operatorname{tr}\left(\psi\left(A_{E}\right)\right).
\end{align*}
Iterating this inequality with $E\setminus E_{1}$ and taking a limit gives the result. 


\end{proof}

Finally, in order to obtain lower-order error from the decoupling, we require the following lemma, which bounds the difference between the trace of $f(A_{E})$ for a union $E$ and the sum of the traces over its individual pieces by exponentially small interaction terms.
\begin{lem}\label{lem:decoupling}
    Suppose $E\subset\mathbb{R}^{2}$ is measurable with $|E|<\infty$. Let $\{E_{n}\}$ be a sequence of measurable sets such that $\cup_{n}E_{n}=E$ and $\{E_{n}\}$ are pairwise disjoint. Then, for $f\in C^{2}[0,1]$ with $f(0)=0$ we have
    \begin{align*}
        \left|\operatorname{tr}\left(f\left(A_{E}\right)\right)-\sum_{n=1}^{\infty}\operatorname{tr}\left(f\left(A_{E_{n}}\right)\right)\right|\leq \frac{\norm{f''}_{\infty}}{2}\sum_{n\neq m}\min\left(|E_{n}|,|E_{m}|\right)e^{-\pi \dist(E_{n},E_{m})^{2}}.
    \end{align*}
\end{lem}
\begin{proof}
    Since $f\in C^2[0,1]$ and $f(0)=0$, Taylor's formula with integral remainder gives, for $x\in[0,1]$,
    \[
        f(x)=f'(0)x+\int_0^xf''(s)(x-s)\,ds=f'(0)x+\int_0^1f''(s)(x-s)_+\,ds.
    \]
    By Proposition~\ref{prop:loc}(2), $\operatorname{tr}(A_E)=|E|=\sum_n|E_n|=\sum_n\operatorname{tr}(A_{E_n})$, so the linear term $f'(0)x$ contributes nothing. Thus, using Lemma~\ref{lem:toep_trace_jensen} and Fubini's theorem (which applies since $0\le(x-s)_+\le x$ and $\sum_n|E_n|<\infty$), we obtain that
    \begin{align*}
         &\left|\operatorname{tr}\left(f\left(A_{E}\right)\right)-\sum_{n=1}^{\infty}\operatorname{tr}\left(f\left(A_{E_{n}}\right)\right)\right|\\
         &\qquad=\left|\operatorname{tr}\left(\int_{0}^{1}f''(s)\left(A_{E}-s\right)_{+}ds\right)-\sum_{n=1}^{\infty}\operatorname{tr}\left(\int_{0}^{1}f''(s)\left(A_{E_{n}}-s\right)_{+}ds\right)\right|\\
         &\qquad=\Bigl|\int_0^1f''(s)\Bigl(\operatorname{tr}\bigl((A_E-s)_+\bigr)
-\sum_{n=1}^\infty\operatorname{tr}\bigl((A_{E_n}-s)_+\bigr)\Bigr)\,ds\Bigr|.
    \end{align*}
    It follows from Lemma~\ref{lem:toep_trace_jensen} with convex $\phi(x) = (x-s)_{+}$ that
    \begin{equation*}
        \sum_{n=1}^\infty\operatorname{tr}\bigl((A_{E_n}-s)_+\bigr)\le\operatorname{tr}\bigl((A_E-s)_+\bigr)
        \qquad(0\le s\le1).
    \end{equation*}
    Since the expression in parentheses above is therefore nonnegative and $|f''|\le\norm{f''}_\infty$, we obtain
    \begin{align*}
    &\Bigl|\operatorname{tr}\bigl(f(A_E)\bigr)-\sum_{n=1}^\infty\operatorname{tr}\bigl(f(A_{E_n})\bigr)\Bigr|\\
    &\qquad\le\|f''\|_\infty\Bigl(\int_0^1\operatorname{tr}\bigl((A_E-s)_+\bigr)\,ds
    -\sum_{n=1}^\infty\int_0^1\operatorname{tr}\bigl((A_{E_n}-s)_+\bigr)\,ds\Bigr).
\end{align*}
    Now, note that
    \begin{align*}
        \int_{0}^{1}(x-s)_{+}ds=x^{2}/2\qquad(x\in[0,1]).
    \end{align*}
    Applying this to each eigenvalue and using Lemma~\ref{lem:toep_trace_jensen} and Tonelli's theorem, we obtain that
    \begin{align*}
        &\int_{0}^{1}\operatorname{tr}\left(\left(A_{E}-s\right)_{+}\right)ds-\sum_{n=1}^{\infty}\int_{0}^{1}\operatorname{tr}\left(\left(A_{E_{n}}-s\right)_{+}\right)ds\\
        &\qquad=\frac{1}{2}\left(\operatorname{tr}\left(A_{E}^{2}\right)-\sum_{n=1}^{\infty}\operatorname{tr}\left(A_{E_{n}}^{2}\right)\right).
    \end{align*}
    We now deal with the first term. Let $\Tilde E(z):=\int_Ee^{-\pi|z-w|^2}\,dw$ be the Berezin transform of $\mathbf 1_E$, and define $\tilde E_n$ in the same way. Then, by Proposition~\ref{prop:loc}(3) with $\Omega=\Omega'=E$, and likewise for each $E_n$, we have
    \begin{align*}
        \operatorname{tr}\left(A_{E}^{2}\right)&=\int_{E}\tilde{E}(z)\,dz\\
        &=\sum_{n=1}^{\infty}\sum_{m=1}^{\infty}\int_{E_{n}}\int_{E_{m}}e^{-\pi|z-w|^{2}}\ dw\,dz\\
        &=\sum_{n=1}^{\infty}\int_{E_{n}}\int_{E_{n}}e^{-\pi|z-w|^{2}}\,dw\,dz\\
        &\qquad+\mathop{\sum\sum}_{n \neq m}\int_{E_{n}}\int_{E_{m}}e^{-\pi|z-w|^{2}}\,dw\,dz\\
        &=\sum_{n=1}^{\infty}\int_{E_{n}}\tilde{E}_{n}(z)\,dz+\mathop{\sum\sum}_{n \neq m}\int_{E_{n}}\int_{E_{m}}e^{-\pi|z-w|^{2}}\,dw\,dz\\
        &=\sum_{n=1}^{\infty}\operatorname{tr}\left(A_{E_{n}}^{2}\right)+\mathop{\sum\sum}_{n \neq m}\int_{E_{n}}\int_{E_{m}}e^{-\pi|z-w|^{2}}\,dw\,dz.
    \end{align*}
    Hence, it is sufficient to estimate the latter term. For this, applying the inequality in Proposition~\ref{prop:loc}(3) to each pair $E_n,E_m$ gives the desired bound.

\end{proof}

\section{A Family of Counterexamples}
We write $\lambda_k(A_\Omega)$, $k \geq 1$ in non-increasing order and repeated multiplicity for the eigenvalues of $A_\Omega$. By Proposition \ref{prop:loc}(1) and (2) they lie in $[0,1]$
and sum to $|\Omega|$. This paper is concerned with the family $A_{R\Omega}$ as $R\to\infty$. Heuristically, $A_{R\Omega}$ has about $R^2|\Omega|$ eigenvalues close to $1$, followed by a \emph{plunge region} of $O(R)$ eigenvalues in $(\delta,1-\delta)$ and then eigenvalues close to $0$. In this section we construct compact sets, consisting of disks on the real axis that accumulate at a point, for which the profile of Conjecture~\ref{conj} holds but the conjectured rate $C/R$ fails by as much as one likes.
Throughout this section we identify $\R^{2}$ with $\C$, and we write $|\partial\Omega|:=\mathcal H^1(\partial\Omega)$ for the one-dimensional Hausdorff measure for boundary of $\Omega$. For compact $\Omega\subset\R^{2}$ with $|\Omega|>0$ and $0<\mathcal H^1(\partial\Omega)<\infty$ the profile in Conjecture~\ref{conj} is
\[
\tau_\Omega(R,k):=\frac12\operatorname{erfc}\Bigl(\sqrt{2\pi}\,\frac{k-R^2|\Omega|}{R\,\mathcal H^1(\partial\Omega)}\Bigr)
=\theta\Bigl(\frac{k-R^2|\Omega|}{R\,\mathcal H^1(\partial\Omega)}\Bigr)\qquad(R>0,\ k\ge1),
\]
so that $\delta_R(\Omega)=\sup_{k\ge1}\bigl|\lambda_k(A_{R\Omega})-\tau_\Omega(R,k)\bigr|$, where
\begin{equation}\label{eq:theta}
\theta(x):=\frac12\operatorname{erfc}\bigl(\sqrt{2\pi}\,x\bigr)=\sqrt2\int_x^\infty e^{-2\pi y^2}\,dy\qquad(x\in\R).
\end{equation}
The function $\theta$ is a decreasing bijection from $\R$ onto $(0,1)$, and
\begin{equation}\label{eq:theta-basic}
\theta'(x)=-\sqrt2\,e^{-2\pi x^2},\qquad\theta(-x)=1-\theta(x),\qquad\theta(x)\le\frac12\,e^{-2\pi x^2}\ \text{ for }x\ge0.
\end{equation}
The inequality holds because, for $x\ge0$,
\[
\theta(x)=\sqrt2\int_0^\infty e^{-2\pi(x+v)^2}\,dv\le e^{-2\pi x^2}\sqrt2\int_0^\infty e^{-2\pi v^2}\,dv=\frac12\,e^{-2\pi x^2}.
\]

\subsection{Infinitely Many Disks}
We now construct the counterexamples. For $c\in\mathbb{C}$ and $\rho>0$, we write
$\overline D(c,\rho):=\{z\in\mathbb{C}:|z-c|\le\rho\}$ for the closed disk and $D(c,\rho):=\{z\in\mathbb{C}:|z-c|<\rho\}$ for the open disk.

\begin{definition}\label{def:K}
Let $r=(r_j)_{j\ge1}$ be a non-increasing sequence of positive numbers with
\[
\sigma:=\sum_{j\ge1}r_j<\infty,\qquad s_m:=\sum_{j\ge m}r_j\quad(m\ge1),
\]
so that $s_1=\sigma$ and $s_m\downarrow0$. Put
\[
c_j:=3s_{j+1}+2r_j,\quad D_j:=\overline D(c_j,r_j),\quad
K_r:=\{0\}\cup\bigcup_{j\ge1}D_j,\quad K_{r,m}:=\{0\}\cup\bigcup_{j\ge m}D_j .
\]
\end{definition}

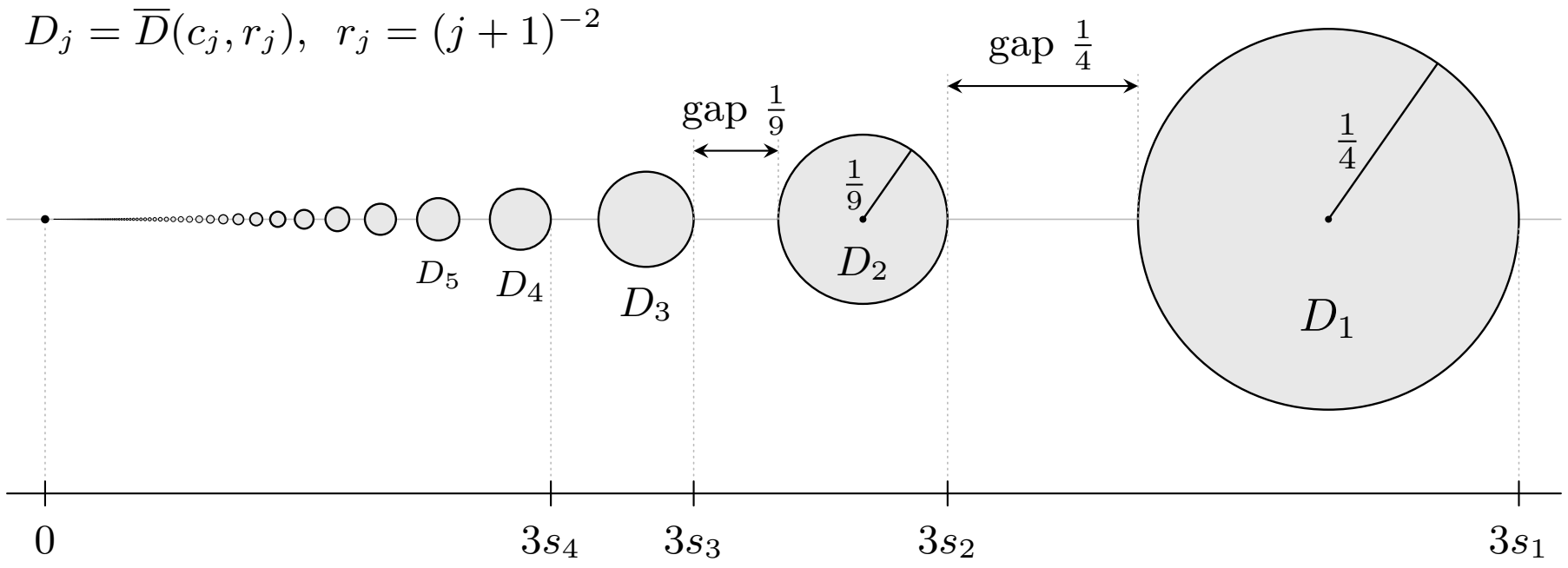
\begin{figure}[ht]
\centering
\begin{tikzpicture}[x=5.8cm,y=5.8cm,line cap=round,>=stealth]
  \draw[gray!55,line width=0.3pt] (-0.05,0) -- (1.99,0);
  \foreach \j in {1,...,300}{
    \pgfmathsetmacro{\q}{1/(\j+2)}
    \pgfmathsetmacro{\s}{\q+\q^2/2+\q^3/6-\q^5/30+\q^7/42}
    \pgfmathsetmacro{\r}{(1/(\j+1))^2}
    \pgfmathsetmacro{\lw}{max(0.1,min(0.45,45*\r))}
    \filldraw[fill=gray!18,draw=black,line width=\lw pt] ({3*\s+2*\r},0) circle (\r);
  }
  \fill (0,0) circle (0.9pt);
  \foreach \c in {1.684802,1.073691}{\fill (\c,0) circle (0.75pt);}
  \draw[line width=0.45pt] (1.684802,0) -- ++(55:0.25)     node[pos=0.5,left=1pt]               {$\tfrac14$};
  \draw[line width=0.45pt] (1.073691,0) -- ++(55:0.111111) node[pos=0.5,left=0.5pt,font=\small] {$\tfrac19$};
  \node at (1.684802,-0.13) {$D_1$};
  \node[font=\small] at (1.073691,-0.058) {$D_2$};
  \node[below=1pt,font=\small] at (0.788969,-0.0625) {$D_3$};
  \node[below=1pt,font=\footnotesize] at (0.623969,-0.04) {$D_4$};
  \node[below=1pt,font=\scriptsize] at (0.516191,-0.027778) {$D_5$};
  \draw[gray!60,densely dotted,line width=0.3pt] (1.184802,0) -- (1.184802,0.19) (1.434802,0) -- (1.434802,0.19);
  \draw[<->,line width=0.4pt] (1.184802,0.175) -- (1.434802,0.175) node[midway,above,font=\small] {gap $\tfrac14$};
  \draw[gray!60,densely dotted,line width=0.3pt] (0.851469,0) -- (0.851469,0.105) (0.962580,0) -- (0.962580,0.105);
  \draw[<->,line width=0.4pt] (0.851469,0.09) -- (0.962580,0.09) node[midway,above,font=\small] {gap $\tfrac19$};
  \node[anchor=north west,font=\small] at (-0.05,0.3) {$D_j=\overline D(c_j,r_j)$, \ $r_j=(j+1)^{-2}$};
  \begin{scope}[yshift=-0.36*5.8cm]
    \draw[line width=0.4pt] (-0.05,0) -- (1.99,0);
    \foreach \x/\lab in {0/0,0.663969/3s_4,0.851469/3s_3,1.184802/3s_2,1.934802/3s_1}{
      \draw[line width=0.4pt] (\x,0.016) -- (\x,-0.016) node[below=1pt,font=\small] {$\lab$};
    }
  \end{scope}
  \foreach \x in {0,0.663969,0.851469,1.184802,1.934802}{
    \draw[gray!55,densely dotted,line width=0.3pt] (\x,-0.012) -- (\x,-0.36+0.02);
  }
\end{tikzpicture}
\caption{The set $K_r$ for $r_j=(j+1)^{-2}$, the sequence of Corollary~\ref{cor:main}(1), drawn to scale. The disk $D_j$ has radius $r_j$ and meets the real axis in $[3s_{j+1}+r_j,\,3s_j]$, so the gap between $D_{j+1}$ and $D_j$ equals the radius of $D_j$. The disks accumulate only at $0$.}
\label{fig:K}
\end{figure}

Thus $K_r$ consists of closed disks on the positive real axis together with their accumulation point $0$ (Figure~\ref{fig:K}). The disk $D_j$ meets the real axis in $[3s_{j+1}+r_j,\,3s_j]$, and the right end of $D_{j+1}$ is $3s_{j+1}$, so the gap between $D_{j+1}$ and $D_j$ equals the radius $r_j$: the gaps are comparable to the radii at every scale. A set $\Omega \subset \mathbb{R}^{2}$ is \emph{regular closed} if it is the closure of its interior $\Omega^\circ$.

\begin{lem}\label{lem:K}
Let $r$ be as in Definition~\ref{def:K}. The sets $D_j$, $K_{r,m}$ and $K_r$ have the following properties.
\begin{enumerate}
\item $D_j\subset\{z:\ 3s_{j+1}+r_j\le\operatorname{Re}z\le3s_j\}$ and $D_j\cap\R=[3s_{j+1}+r_j,3s_j]$. For $i<j$,
\[
\operatorname{dist}(D_i,D_j)=r_i+3\sum_{l=i+1}^{j-1}r_l\ \ge\ \max\bigl\{r_i,\ (j-i)\,r_j\bigr\},
\]
and $\operatorname{dist}(\{0\},D_j)=3s_{j+1}+r_j\ge r_j$.
\item $K_{r,m}\subset\overline D(\tfrac32s_m,\tfrac32s_m)$; in particular $\operatorname{diam}K_{r,m}\le3s_m$. Moreover $K_r$ is compact.
\item $\partial K_r=\{0\}\cup\bigcup_j\partial D_j$. Hence $\mathcal H^1(\partial K_r\cap K_{r,m})=2\pi s_m$ and $\mathcal H^1(\partial K_r)=2\pi\sigma$.
\item $|K_r|=\pi\sum_jr_j^2$, and $A_{RK_r}=A_{\bigcup_jRD_j}$ for every $R>0$.
\item $K_r^\circ=\bigcup_jD_j^\circ$, and $K_r$ is regular closed.
\end{enumerate}
\end{lem}
Most of these properties follow directly from the construction. Notice that $K_r^\circ=\bigcup_jD_j^\circ$ and $K_r^\circ$ has closure containing every $D_j$ and $0=\lim_jc_j$, so it equals $K_r$.

Halvdansson \cite{halvdansson2025empirical} suggests that his conjecture may require additional regularity of the boundary, and mentions \textit{maximally Ahlfors regular boundaries}. The notion is the following:
\begin{definition}\label{def:ahlfors}
Let $\Omega\subset\mathbb \R^2$ be compact with $0<\mathcal H^1(\partial\Omega)<\infty$. Then $\Omega$ has
\emph{maximally Ahlfors regular boundary} if
\[
\kappa_{\partial\Omega}:=\inf_{0<r\le\mathcal H^1(\partial\Omega)}\ \inf_{z\in\partial\Omega}\
\frac{\mathcal H^1\bigl(\partial\Omega\cap D(z,r)\bigr)}{r}>0 .
\]
\end{definition}
The sets $K_r$ have this property as soon as no radius exceeds the sum of the following ones, for instance when $r_j=2^{-j}$ or $r_j=(j+1)^{-2}$.
\begin{lem}\label{lem:ahlfors}
Let $r$ be as in Definition~\ref{def:K} and suppose that $r_n\le s_{n+1}$ for all $n\ge1$. Then
\[
\mathcal H^1\bigl(\partial K_r\cap D(z,\rho)\bigr)\ \ge\ \min\bigl\{\tfrac\pi3\,\rho,\ 2\pi\sigma\bigr\}
\qquad\text{for all }z\in\partial K_r\text{ and }\rho>0 .
\]
Consequently, $K_r$ has maximally Ahlfors regular boundary with $\kappa_{\partial K_r}=1$.
\end{lem}
\begin{proof}
Fix $z\in\partial K_r$ and $\rho>0$. The circle $\partial D(z,\rho)$ differs from every $\partial D_i$, because its center lies on $\partial K_r$ and the center of $D_i$ does not. Hence it meets each $\partial D_i$ in at most two points, so that $\mathcal H^1(\partial K_r\cap\partial D(z,\rho))=0$ by Lemma~\ref{lem:K}(3), and we may replace $D(z,\rho)$ by the closed disk $\overline D(z,\rho)$. We distinguish three cases.
\begin{itemize}
    \item Suppose $z\in\partial D_j$ and $\rho\le2r_j$. Then $\partial D_j\cap D(z,\rho)$ is an arc of length $4r_j\arcsin\frac\rho{2r_j}\ge2\rho$.
    \item Suppose there is $n\ge1$ with $z\in K_{r,n}$ and $3s_n\le\rho$. Take the least such $n$. By Lemma~\ref{lem:K}(2), $K_{r,n}\subset\overline D(z,\rho)$, so by Lemma~\ref{lem:K}(3) the measure is at least $2\pi s_n$. If $n=1$, this is $2\pi\sigma$. If $n\ge2$, then $z\in K_{r,n-1}$, and minimality gives $3s_{n-1}>\rho$. Since $s_{n-1}=r_{n-1}+s_n\le2s_n$ by assumption, we get $2\pi s_n\ge\pi s_{n-1}>\frac\pi3\,\rho$.
    \item Suppose neither of the two cases above holds. Since $0\in K_{r,n}$ for all $n$ and $s_n\to0$, we have $z\ne0$. Therefore $z\in\partial D_j$ for some $j$ with $\rho>2r_j$, and using $z\in K_{r,j}$ we have $\rho<3s_j$. If $\rho<3r_j$, then $\partial D_j\subset\overline D(z,2r_j)\subset D(z,\rho)$ and the measure is at least $2\pi r_j>\frac{2\pi}3\,\rho$. Let now $3r_j\le\rho<3s_j$, and let $l\ge j$ be the largest index with $3(s_j-s_{l+1})\le\rho$. The point $p:=3s_{j+1}$ satisfies $|z-p|\le|z-c_j|+|c_j-p|=3r_j$, and for $j<i\le l$ and $w\in D_i$ we have $|w-p|\le r_i+(p-c_i)\le3(s_{j+1}-s_{i+1})$. Hence $|w-z|\le3(s_j-s_{i+1})\le\rho$. Since also $D_j\subset\overline D(z,2r_j)$, we conclude that $D_j\cup\dots\cup D_l\subset\overline D(z,\rho)$, and the measure is at least $2\pi(r_j+\dots+r_l)=2\pi(s_j-s_{l+1})$. By the maximality of $l$ and $r_{l+1}\le r_j\le s_j-s_{l+1}$,
    \[
    \rho<3(s_j-s_{l+2})=3(s_j-s_{l+1})+3r_{l+1}\le6(s_j-s_{l+1}),
    \]
    so the measure exceeds $\frac\pi3\,\rho$.
\end{itemize}
For the last statement, recall that $\mathcal H^1(\partial K_r)=2\pi\sigma$. If $0<\rho\le2\pi\sigma$, then $\min\{\frac\pi3\,\rho,2\pi\sigma\}\ge\rho$, which gives $\kappa_{\partial K_r}\ge1$, and $\kappa_{\partial\Omega}\le1$ holds for every $\Omega$ by Definition~\ref{def:ahlfors}.
\end{proof}

We now turn to the eigenvalues of $A_{RK_r}$. Two features of $K_r$ matter. First, the gaps are large enough that the localization operators of the dilated disks $RD_j$ nearly decouple (Lemma~\ref{lem:decoupling}). Second, the radii may decrease so slowly that, at every scale $R$, a substantial part of $\mathcal H^1(\partial K_r)$ comes from disks $RD_j$ of radius less than $1$. The second feature makes the rate fail. Indeed, a rate in the conjecture forces $\operatorname{tr}(A_{R\Omega}-A_{R\Omega}^2)$ to be at least $R\,\mathcal H^1(\partial\Omega)/(2\pi)$, up to lower order terms (Proposition~\ref{prop:rate}). This trace, however, does not see the disks of $R\Omega$ whose radius is small compared with $1$, although their circumference is counted in $\mathcal H^1(\partial\Omega)$.

We shall use two properties of the function $\theta$ of \eqref{eq:theta}:
\begin{equation}\label{eq:theta-int}
\int_{\R}\theta(1-\theta)\,dx=\frac1{2\pi},\qquad
\int_{|x|>X}\theta(1-\theta)\,dx\le\frac12\,e^{-2\pi X^2}\quad(X\ge0).
\end{equation}
Indeed, by \eqref{eq:theta-basic},
\[
\int_{|x|>X}\theta(1-\theta)\,dx\le2\int_X^\infty\theta(x)\,dx\le\int_X^\infty e^{-2\pi x^2}\,dx\le\frac12\,e^{-2\pi X^2},
\]
and integrating by parts twice, we obtain
\begin{align*}
\int_{\R}\theta(1-\theta)\,dx&=-\int_{\R}x\,\theta'(x)\bigl(1-2\theta(x)\bigr)\,dx
=-\frac{\sqrt2}{2\pi}\int_{\R}e^{-2\pi x^2}\theta'(x)\,dx\\
&=\frac1\pi\int_{\R}e^{-4\pi x^2}\,dx=\frac1{2\pi}.
\end{align*}

\begin{prop}\label{prop:rate}
Let $\Omega\subset\R^2$ be compact with $|\Omega|>0$ and $0<\mathcal H^1(\partial\Omega)<\infty$. Then, for all $R>0$ and all $0<X<R|\Omega|/\mathcal H^1(\partial\Omega)$,
\[
\operatorname{tr}\bigl(A_{R\Omega}-A_{R\Omega}^2\bigr)\ \ge\ R\,\mathcal H^1(\partial\Omega)\Bigl(\frac1{2\pi}-\frac12\,e^{-2\pi X^2}\Bigr)-1-\bigl(2XR\,\mathcal H^1(\partial\Omega)+1\bigr)\,\delta_R(\Omega).
\]
\end{prop}
\begin{proof}
Write $h:=1/(R\,\mathcal H^1(\partial\Omega))$, $x_k:=(k-R^2|\Omega|)h$ for $k\in\N$, $\lambda_k:=\lambda_k(A_{R\Omega})$ and $g:=\theta(1-\theta)$, so that $\tau_\Omega(R,k)=\theta(x_k)$. Let $W$ be the set of all $k\in\N$ with $|x_k|\le X$. It is clear that $W$ has at most $2XR\,\mathcal H^1(\partial\Omega)+1$ elements. For $t,u\in[0,1]$ we have $|t(1-t)-u(1-u)|=|t-u|\,|1-t-u|\le|t-u|$, hence $\lambda_k(1-\lambda_k)\ge g(x_k)-\delta_R(\Omega)$ for all $k\ge1$. Since $\lambda_k(1-\lambda_k)\ge0$ for all $k$,
\begin{align*}
\operatorname{tr}\bigl(A_{R\Omega}-A_{R\Omega}^2\bigr)=\sum_{k\ge1}\lambda_k(1-\lambda_k)&\ge\sum_{k\in W}\lambda_k(1-\lambda_k)\\
&\ge\sum_{k\in W}g(x_k)-\bigl(2XR\,\mathcal H^1(\partial\Omega)+1\bigr)\,\delta_R(\Omega).
\end{align*}
By \eqref{eq:theta-int} it remains to show that $h\sum_{k\in W}g(x_k)\ge\int_{-X}^Xg(x)\,dx-h$. The function $g$ takes values in $[0,\frac14]$. Since $\theta$ is decreasing, $g$ is non-decreasing where $\theta\ge\frac12$ and non-increasing where $\theta\le\frac12$, so its total variation is at most $\frac12$. The intervals $[x_k,x_k+h)$, $k\in W$, cover $[-X,X]$ up to a set of length less than $h$, and on each of them $g\le g(x_k)+v_k$, where $v_k$ is the variation of $g$ on $[x_k,x_k+h]$. Therefore
\[
\int_{-X}^Xg(x)\,dx\le h\sum_{k\in W}\bigl(g(x_k)+v_k\bigr)+\frac h4\le h\sum_{k\in W}g(x_k)+h.\qedhere
\]
\end{proof}

The following fact about disks is necessary for our proof.
\begin{lem}\label{lem:disk-trace}
Let $D\subset\R^2$ be an open or closed disk of radius $\rho>0$. Then
\[
\operatorname{tr}\bigl(A_D-A_D^2\bigr)\le\min\bigl\{\pi\rho^2,\ \rho\bigr\}.
\]
\end{lem}
\begin{proof}
By Proposition~\ref{prop:loc}(1),(2), $\operatorname{tr}(A_D-A_D^2)\le\operatorname{tr}A_D=\pi\rho^2$. By Proposition~\ref{prop:loc}(4) and the substitution $w=z+v$,
\[
\operatorname{tr}\bigl(A_D-A_D^2\bigr)=\int_{\R^2}e^{-\pi|v|^2}\,\bigl|\{z\in D:\ z+v\notin D\}\bigr|\,dA(v).
\]
Every line parallel to $v$ meets the set $\{z\in D:z+v\notin D\}$ in a segment of length at most $|v|$, and the lines that meet $D$ fill a strip of width $2\rho$. Hence this set has area at most $2\rho|v|$. Since $\int_{\R^2}|v|\,e^{-\pi|v|^2}\,dA(v)=2\pi\int_0^\infty t^2e^{-\pi t^2}\,dt=\frac12$, the claim follows.
\end{proof}

\begin{thm}\label{thm:main}
Let $r$ be as in Definition~\ref{def:K}, and for $R>0$ let $n(R):=\min\{j\ge1:\ 2\pi Rr_j\le1\}$. Then, for all $R>0$ and all $0<X<R|K_r|/(2\pi\sigma)$,
\begin{equation}\label{eq:Kr-main}
R\,s_{n(R)}\ \le\ 2\pi\sigma R\,e^{-2\pi X^2}+2+\bigl(8\pi\sigma XR+2\bigr)\,\delta_R(K_r).
\end{equation}
In particular, for all sufficiently large $R$,
\begin{equation}\label{eq:Kr-log}
\delta_R(K_r)\ \ge\ \frac{R\,s_{n(R)}-2\pi\sigma-2}{4\sqrt{2\pi}\,\sigma R\sqrt{\log R}+2}.
\end{equation}
\end{thm}
Here $2\pi s_{n(R)}$ is the total length of the circles $\partial D_j$ for which the dilated disk $RD_j$ has radius at most $1/(2\pi)$.
\begin{proof}
Put $E_j:=RD_j$ and $E:=\bigcup_jE_j$. The $E_j$ are pairwise disjoint closed disks of radius $Rr_j$, and $A_{RK_r}=A_E$ by Lemma~\ref{lem:K}(4).

First, by Proposition~\ref{prop:loc}(2),(3),
\[
\operatorname{tr}A_E=\sum_j\operatorname{tr}A_{E_j},\qquad
\operatorname{tr}A_E^2=\sum_{i,j}\int_{E_i}\!\int_{E_j}e^{-\pi|z-w|^2}\,dA(w)\,dA(z)\ \ge\ \sum_j\operatorname{tr}A_{E_j}^2 .
\]
Hence, by Lemmas~\ref{lem:disk-trace} and \ref{lem:toep_trace_jensen} in the concave case,
\[
\operatorname{tr}\bigl(A_{RK_r}-A_{RK_r}^2\bigr)\le\sum_j\operatorname{tr}\bigl(A_{E_j}-A_{E_j}^2\bigr)\le\sum_j\min\bigl\{\pi R^2r_j^2,\ Rr_j\bigr\}.
\]
Since $r$ is non-increasing, $2\pi Rr_j\le1$ for all $j\ge n(R)$, and for these $j$ we have $\pi R^2r_j^2\le\frac12Rr_j$. Therefore
\begin{equation}\label{eq:Kr-upper}
\operatorname{tr}\bigl(T_{RK_r}-T_{RK_r}^2\bigr)\le\sum_{j<n(R)}Rr_j+\frac12\sum_{j\ge n(R)}Rr_j=R\sigma-\frac12\,R\,s_{n(R)} .
\end{equation}

For a lower bound from the conjectured profile, since $\mathcal H^1(\partial K_r)=2\pi\sigma$ by Lemma~\ref{lem:K}(3), Proposition~\ref{prop:rate} with $\Omega=K_r$ gives, for $0<X<R|K_r|/(2\pi\sigma)$,
\[
\operatorname{tr}\bigl(A_{RK_r}-A_{RK_r}^2\bigr)\ \ge\ R\sigma-\pi\sigma R\,e^{-2\pi X^2}-1-\bigl(4\pi\sigma XR+1\bigr)\,\delta_R(K_r).
\]
Comparing with \eqref{eq:Kr-upper} proves \eqref{eq:Kr-main}. For $X:=\sqrt{\log R/(2\pi)}$, which is admissible for all sufficiently large $R$, we have $e^{-2\pi X^2}=1/R$ and $8\pi\sigma X=4\sqrt{2\pi}\,\sigma\sqrt{\log R}$, and \eqref{eq:Kr-main} becomes \eqref{eq:Kr-log}.
\end{proof}

The next lemma provides sequences whose tails decay as slowly as we wish.
\begin{lem}\label{lem:slowseq}
Let $(e_n)_{n\ge1}$ be a sequence of non-negative numbers with $e_n\to0$. Then there is a sequence $r$ as in Definition~\ref{def:K} with $\sigma=1$ such that $r_n\le s_{n+1}$ for all $n\ge1$ and $s_n\ge e_n$ for all sufficiently large $n$.
\end{lem}
\begin{proof}
Choose integers $1=x_0<x_1<x_2<\cdots$ such that the gaps $x_{k+1}-x_k$ are non-decreasing in $k$ and such that $e_n\le2^{-k-1}$ for all $n\ge x_k$ and all $k\ge1$. Let $s:[1,\infty)\to(0,1]$ be the piecewise linear function with $s(x_k)=2^{-k}$ for all $k\ge0$, and put $r_n:=s(n)-s(n+1)$. On $[x_k,x_{k+1}]$ the function $s$ has slope $-2^{-k-1}/(x_{k+1}-x_k)$, and the absolute values of these slopes are non-increasing in $k$. Hence $r$ is positive and non-increasing, $s_n=s(n)$ and $\sigma=s(1)=1$. If $x_k\le n<x_{k+1}$, then
\[
r_n=\frac{2^{-k-1}}{x_{k+1}-x_k}\le2^{-k-1}=s(x_{k+1})\le s_{n+1}\le s_n ,
\]
and $2^{-k-1}\ge e_n$ if $k\ge1$.
\end{proof}

\begin{cor}\label{cor:main}
\begin{enumerate}
\item Let $r_j:=(j+1)^{-2}$. Then $K_r$ is compact and regular closed, it has maximally Ahlfors regular boundary, and there is $c>0$ such that
\[
\delta_R(K_r)\ \ge\ \frac{c}{\sqrt{R\log R}}\qquad\text{for all sufficiently large }R .
\]
In particular $R\,\delta_R(K_r)\to\infty$, so Conjecture~\ref{conj} fails for $K_r$, and hence also when it is restricted to regular closed sets with maximally Ahlfors regular boundary.
\item Let $\varepsilon:(0,\infty)\to(0,\infty)$ satisfy $\varepsilon(R)\to0$ as $R\to\infty$. Then there is a sequence $r$ as in Definition~\ref{def:K} such that $K_r$ is compact and regular closed, has maximally Ahlfors regular boundary, and
\[
\delta_R(K_r)\ \ge\ \varepsilon(R)\qquad\text{for all sufficiently large }R .
\]
\end{enumerate}
\end{cor}
\begin{proof}
(1) Comparing with $\int x^{-2}\,dx$ gives $\frac1{m+1}\le s_m\le\frac1m$ for all $m\ge1$. In particular $r_m=(m+1)^{-2}\le\frac1{m+2}\le s_{m+1}$, so $K_r$ has the stated properties by Lemma~\ref{lem:K} and Lemma~\ref{lem:ahlfors}. Moreover $n(R)+1\le\sqrt{2\pi R}+1$, hence $R\,s_{n(R)}\ge R/(\sqrt{2\pi R}+1)\ge\frac13\sqrt R$ for $R\ge5$, and the claim follows from \eqref{eq:Kr-log}.

(2) We may assume that $\varepsilon(R)\ge1/R$ for all $R$. Choose $R_1>1$ such that $\varepsilon(R)<1$ for $R\ge R_1$, and put
\begin{align*}
h(R)&:=17\,\varepsilon(R)\sqrt{\log\bigl(e/\varepsilon(R)\bigr)}+\frac4R\qquad(R\ge R_1),\\
e_n&:=\sup\Bigl\{h(R):\ R\ge\max\bigl\{R_1,\tfrac{n-1}{2\pi}\bigr\}\Bigr\}\qquad(n\ge1).
\end{align*}
Then $e_n$ is finite and $e_n\to0$. Let $r$ be the sequence of Lemma~\ref{lem:slowseq}. Then $K_r$ is compact and regular closed by Lemma~\ref{lem:K}, and it has maximally Ahlfors regular boundary by Lemma~\ref{lem:ahlfors}. Since $\sigma=1$, fewer than $2\pi R$ of the radii exceed $1/(2\pi R)$, that is, $n(R)\le2\pi R+1$; moreover $n(R)\to\infty$ as $R\to\infty$. Hence, for all sufficiently large $R$,
\begin{equation}\label{eq:Kr-tail}
s_{n(R)}\ \ge\ e_{n(R)}\ \ge\ h(R).
\end{equation}
Suppose now that $\delta_R(K_r)<\varepsilon(R)$ for such an $R$, and apply \eqref{eq:Kr-main} with $X:=\sqrt{\log(1/\varepsilon(R))/(2\pi)}$. This $X$ is admissible for large $R$ because $\varepsilon(R)\ge1/R$, and $e^{-2\pi X^2}=\varepsilon(R)$. Writing $\varepsilon:=\varepsilon(R)$, we obtain
\[
R\,s_{n(R)}<2\pi R\,\varepsilon+2+\Bigl(4\sqrt{2\pi}\,R\sqrt{\log(1/\varepsilon)}+2\Bigr)\varepsilon\le17\,R\,\varepsilon\sqrt{\log(e/\varepsilon)}+4=R\,h(R),
\]
which contradicts \eqref{eq:Kr-tail}. Hence $\delta_R(K_r)\ge\varepsilon(R)$ for all sufficiently large $R$.
\end{proof}

\begin{remark}\label{rem:geometric}
For $r_j=(j+1)^{-p}$ with $p>1$, the proof of Corollary~\ref{cor:main}(1) gives $\delta_R(K_r)\ge c_p\,R^{-(1-1/p)}(\log R)^{-1/2}$ for large $R$. On the other hand, Theorem~\ref{thm:main} gives no information when the radii decay geometrically: for $r_j=2^{-j}$ one has $s_n=2r_n$, hence $R\,s_{n(R)}\le1/\pi$ for all $R$.
\end{remark}

We finally show that the conjectured profile itself is correct for every $K_r$, so that only the rate fails.
\begin{prop}\label{prop:profile}
Let $r$ be as in Definition~\ref{def:K}. Then $\delta_R(K_r)\to0$ as $R\to\infty$.
\end{prop}
\begin{proof}
 By Theorem~\ref{equivalent_to_conjecture} below, with $|\partial\Omega|=\mathcal H^1(\partial\Omega)$ and $F=\theta$, it therefore suffices to verify statement $(3)$ of that theorem for $\Omega=K_r$. The functions $f^{\pm}$ in the proof of $(3)\Rightarrow(2)$ may be chosen in $C^2[0,1]$, so let $f\in C^2[0,1]$ with $f(0)=0$ be such that $f'$ has compact support in $(0,1)$. Put $E_j:=RD_j$ and $\mu_j:=|E_j|=\pi R^2r_j^2$, and recall that $A_{RK_r}=A_{\bigcup_jE_j}$.

By Proposition~\ref{prop:oldfield}, statement $(2)$ of Theorem~\ref{equivalent_to_conjecture} holds for the closed unit disk with $F= \theta$. Hence so does statement $(3)$. This implies, with the number $c_f:=\int_0^1f'(\lambda)\,\theta^{-1}(\lambda)\,d\lambda$, the coefficient of $|\partial\Omega|R$ in $(3)$ depending only on $f$ and $\theta$, it holds that
\[
\operatorname{tr}f\bigl(A_{\overline D(0,\rho)}\bigr)=f(1)\,\pi\rho^2+2\pi c_f\,\rho+\rho\,\omega_f(\rho),\qquad\omega_f(\rho)\to0\quad(\rho\to\infty).
\]
The function $\omega_f$ is bounded on $(0,\infty)$. Indeed, $g(t):=f(t)-f(1)t$ satisfies $g(0)=g(1)=0$ and $|g'|\le2\|f'\|_\infty$, so $|g(t)|\le4\|f'\|_\infty\,t(1-t)$ on $[0,1]$, and Lemma~\ref{lem:disk-trace} gives
\[
\bigl|\operatorname{tr}f\bigl(A_{\overline D(0,\rho)}\bigr)-f(1)\pi\rho^2\bigr|=\bigl|\operatorname{tr}g\bigl(A_{\overline D(0,\rho)}\bigr)\bigr|\le4\|f'\|_\infty\,\rho\qquad(\rho>0).
\]
By Proposition~\ref{prop:loc}(4), $A_{E+c}=\pi(c)A_E\pi(c)^*$ has the same eigenvalues as $A_E$ for every $c\in\R^{2}$ and every measurable $E$ with $|E|<\infty$, so $\operatorname{tr}f(A_{E_j})=\operatorname{tr}f\bigl(A_{\overline D(0,Rr_j)}\bigr)$. Since $\sum_j\mu_j=R^2|K_r|$ and $\sum_jr_j=\sigma$, we get
\[
\sum_j\operatorname{tr}f(A_{E_j})=f(1)\,|K_r|R^2+2\pi\sigma\,c_f\,R+R\sum_jr_j\,\omega_f(Rr_j),
\]
and the last sum tends to $0$ as $R\to\infty$ by dominated convergence.

Now we consider a decoupling argument of disks. Let $i<j$. By Lemma~\ref{lem:K}(1), $\dist(E_i,E_j)\ge R(j-i)r_j$, so
\[
\min\bigl(|E_i|,|E_j|\bigr)\,e^{-\pi\dist(E_i,E_j)^2}\le\mu_j\,e^{-(j-i)^2\mu_j}.
\]
For $\mu>0$ we have $\sum_{d\ge1}e^{-d^2\mu}\le\min\bigl\{(e^\mu-1)^{-1},\int_0^\infty e^{-x^2\mu}\,dx\bigr\}\le\min\{\mu^{-1},\mu^{-1/2}\}$. Hence, for each $j$, the sum over $i<j$ is at most $\min\{1,\sqrt{\mu_j}\}$, and Lemma~\ref{lem:decoupling} gives
\[
\Bigl|\operatorname{tr}f(A_{RK_r})-\sum_j\operatorname{tr}f(A_{E_j})\Bigr|\le\norm{f''}_\infty\sum_j\min\bigl\{1,\sqrt\pi\,Rr_j\bigr\}=o(R),
\]
again by dominated convergence, since $\sum_j\min\{R^{-1},\sqrt\pi\,r_j\}\to0$.

We conclude that $\operatorname{tr}f(A_{RK_r})=f(1)\,|K_r|R^2+c_f\,\mathcal H^1(\partial K_r)\,R+o(R)$, which is statement $(3)$ for $\Omega=K_r$.
\end{proof}
Corollary~\ref{cor:main} and Proposition~\ref{prop:profile} show that the conjectured profile is correct for every set $K_r$, but that there is no function $\varepsilon(R)\to0$ such that every compact, regular closed set $\Omega$ with maximally Ahlfors regular boundary satisfies $\delta_R(\Omega)\le C_\Omega\,\varepsilon(R)$ for all large $R$ (apply Corollary~\ref{cor:main}(2) to $\sqrt{\varepsilon}$).


We now show that three descriptions of the eigenvalues of $A_{R\Omega}$ are equivalent: uniform convergence to a profile, two-term asymptotics of the eigenvalue counting function, and two-term asymptotics of traces. We abbreviate $\lambda_{k}(R\Omega):=\lambda_{k}(A_{R\Omega})$, and
\[
N_{R}(\lambda):=\#\{k\geq 1:\ \lambda_{k}(R\Omega)>\lambda\}\qquad(0<\lambda<1)
\]
denotes the eigenvalue counting function of $A_{R\Omega}$.
\begin{thm}\label{equivalent_to_conjecture}
    Suppose $\Omega\subset\mathbb{R}^{2}$ is measurable with $0<|\Omega|<\infty$ and $0<|\partial\Omega|<\infty$, and let $F:\mathbb{R}\to(0,1)$ be uniformly continuous, strictly decreasing, and onto, so that $F^{-1}:(0,1)\to\mathbb{R}$ is continuous and decreasing. The following are equivalent:
    \begin{itemize}
        \item[1.] 
        \begin{align*}
            \sup_{k\geq 1}\left|\lambda_{k}(R\Omega)-F\left(\frac{k-R^{2}|\Omega|}{R|\partial \Omega|}\right)\right|\to 0
        \end{align*}
        as $R\to\infty$. 
        \item[2.]
         \begin{align*}
         N_{R}(\lambda)=|\Omega|R^{2}+|\partial\Omega|F^{-1}(\lambda)R+o(R)
        \end{align*}
        for any $\lambda\in(0,1)$ as $R\to\infty$.
        \item[3.] For any $f\in C^{1}[0,1]$ with $f(0)=0$ whose derivative $f'$ has compact support in $(0,1)$, as $R \to \infty$,
        \begin{align*}
            \text{tr}\left(f\left(A_{R\Omega}\right)\right)=f(1)|\Omega|R^{2}+\left(\int_{0}^{1}f'(F(\lambda))d\lambda\right)|\partial\Omega|R+o(R). 
        \end{align*}
    \end{itemize}
\end{thm}
The function $F=\theta$ of \eqref{eq:theta} satisfies the assumptions of Theorem~\ref{equivalent_to_conjecture}. For this choice, statement $(1)$ says that $\delta_{R}(\Omega)\to 0$, and $F^{-1}(\lambda)=\operatorname{erfc}^{-1}(2\lambda)/\sqrt{2\pi}$ in statements $(2)$ and $(3)$.
\begin{proof}
    We first prove that $(1)$ implies $(2)$. Let $\lambda \in (0,1)$ and let $0<\varepsilon<\min\{{\lambda, 1-\lambda}\}$. There is an $R_{0}>0$ such that for all $R>R_{0}$ and all $k\in\mathbb{N}$
    \begin{align*}
        F\left(\frac{k-R^{2}|\Omega|}{R|\partial \Omega|}\right)-\varepsilon\leq\lambda_{k}(R\Omega)\leq F\left(\frac{k-R^{2}|\Omega|}{R|\partial \Omega|}\right)+\varepsilon.
    \end{align*}
    Setting $k=N_{R}(\lambda)$ in the above, we have that 
    \begin{align*}
        \lambda<\lambda_{N_{R}(\lambda)}(R\Omega)\leq  F\left(\frac{N_{R}(\lambda)-R^{2}|\Omega|}{R|\partial \Omega|}\right)+\varepsilon
    \end{align*}
    and hence since $F$ is decreasing,
    \begin{align*}
        \frac{N_{R}(\lambda)-R^{2}|\Omega|}{R|\partial\Omega|}\leq F^{-1}\left(\lambda-\varepsilon\right).
    \end{align*}
    Subtracting $F^{-1}(\lambda)$ on both sides, we obtain 
    \begin{align*}
        \frac{N_{R}(\lambda)-R^{2}|\Omega|}{R|\partial\Omega|} -F^{-1}(\lambda) \leq F^{-1}(\lambda-\varepsilon)-F^{-1}(\lambda).
    \end{align*}
    Now, letting $k=N_{R}(\lambda)+1$ we have that 
    \begin{align*}
         F\left(\frac{N_{R}(\lambda)+1-R^{2}|\Omega|}{R|\partial \Omega|}\right)-\varepsilon\leq\lambda_{k}(R\Omega)<\lambda.
    \end{align*}
    Rearranging, we obtain 
    \begin{align*}
        \frac{N_{R}(\lambda)-R^{2}|\Omega|}{R|\partial \Omega|}-F^{-1}(\lambda)\geq F^{-1}(\lambda+\varepsilon)-F^{-1}(\lambda)-\frac{1}{R|\partial\Omega|}. 
    \end{align*}
    Letting $R\to\infty$ and then $\varepsilon\to 0$, the result follows from the continuity of $F^{-1}$.
    
      We now prove that $(2)$ implies $(1)$. For this, fix a partition $\{r_{\ell}\}_{\ell=1}^{n}$ of $[0,1]$ such that $r_{1}<\varepsilon$, $r_{\ell+1}-r_{\ell}<\varepsilon$, and $r_{n}>1-\varepsilon$. By assumption, there are $R_{\ell}>0$ such that for $R>R_{\ell}$, 
    \begin{align*}
        \frac{N_{R}(r_{\ell})-R^{2}|\Omega|}{R|\partial\Omega|}-\varepsilon\leq F^{-1}(r_{\ell})\leq \frac{N_{R}(r_{\ell})-R^{2}|\Omega|}{R|\partial\Omega|}+\varepsilon,
    \end{align*}
    since $F$ is decreasing,
    \begin{align*}
         F\left(\frac{N_{R}(r_{\ell})-R^{2}|\Omega|}{R|\partial\Omega|}+\varepsilon\right)\leq r_{\ell}\leq F\left(\frac{N_{R}(r_{\ell})-R^{2}|\Omega|}{R|\partial\Omega|}-\varepsilon\right). \tag{4.1}
    \end{align*}
    Let $R>\max\{R_{\ell}\}$ and $k\in\mathbb{N}$. Denote $\omega$ be the modulus of continuity of $F$. Recall that $\lambda_{k}<\lambda$ if and only if $N_{R}(\lambda)<k$. There are three cases: 1. $\lambda_{k}(R\Omega)<r_{1}$, 2. there is an $\ell$ such that $\lambda_{k}\in (r_{\ell},r_{\ell+1}]$, 3. $\lambda_{k}>r_{n}$. Notice that if $\lambda_{k}<r_{1}$, then $\lambda_{k}<\varepsilon$. 
    
    Suppose first that $\lambda_k \in (r_k, r_{k+1}]$. Since $\lambda_k > r_\ell$, we have $k \leq N_R(r_\ell)$ and $\lambda_k \leq r_{\ell +1} \leq r_{\ell} +\epsilon$. Then,
    \begin{align*}
        F\left(\frac{k-R^{2}|\Omega|}{R|\partial\Omega|}\right)-\lambda_{k}\geq& F\left(\frac{k-R^{2}|\Omega|}{R|\partial\Omega|}\right)-r_{\ell}\\
        \geq& F\left(\frac{k-R^{2}|\Omega|}{R|\partial\Omega|}\right)-F\left(\frac{N_{R}(r_{\ell})-R^{2}|\Omega|}{R|\partial\Omega|}-\varepsilon\right)\\
        \geq& F\left(\frac{k-R^{2}|\Omega|}{R|\partial\Omega|}\right)-F\left(\frac{k-R^{2}|\Omega|}{R|\partial\Omega|}-\varepsilon\right)\\
        \geq&-\omega\left(\varepsilon\right). 
    \end{align*}
    Likewise, consider $\lambda_k \leq r_{\ell+1}$, we have $k > N_R(r_{\ell +1})$ and $\lambda_k \ge r_{\ell +1} \ge r_{\ell} +\epsilon$. Then,
    \begin{align*}
        \lambda_{k}-F\left(\frac{k-R^{2}|\Omega|}{R|\partial\Omega|}\right)\leq& r_{\ell+1}-F\left(\frac{k-R^{2}|\Omega|}{R|\partial\Omega|}\right)\\
        \leq& F\left(\frac{N_{R}(r_{\ell+1})-R^{2}|\Omega|}{R|\partial\Omega|}-\varepsilon\right)-F\left(\frac{k-R^{2}|\Omega|}{R|\partial\Omega|}\right)\\
        \leq&F\left(\frac{k-R^{2}|\Omega|}{R|\partial\Omega|}-\varepsilon\right)-F\left(\frac{k-R^{2}|\Omega|}{R|\partial\Omega|}\right)\\
        \leq& \omega\left(\varepsilon\right). 
    \end{align*}
    Thus, 
    \begin{align*}
        \left|\lambda_{k}-F\left(\frac{k-R^{2}|\Omega|}{R|\partial\Omega|}\right)\right|\leq\omega(\varepsilon).
    \end{align*}
      If $\lambda_{k}\leq r_{1}$, then $0\leq\lambda_{k}<\varepsilon$ and $k>N_{R}(r_{1})$, so $(3.1))$ gives
    \begin{align*}
        0\leq F\left(\frac{k-R^{2}|\Omega|}{R|\partial\Omega|}\right)\leq& F\left(\frac{k-R^{2}|\Omega|}{R|\partial\Omega|}+\varepsilon\right)+\omega(\varepsilon)\\
        \leq& F\left(\frac{N_{R}(r_{1})-R^{2}|\Omega|}{R|\partial\Omega|}+\varepsilon\right)+\omega(\varepsilon)\\
        \leq& r_{1}+\omega(\varepsilon)<\varepsilon+\omega(\varepsilon),
    \end{align*}
    and the same bound for the difference holds. Finally, if $\lambda_{k}>r_{n}>1-\varepsilon$, then $1-\varepsilon<\lambda_{k}\leq 1$ and $k\leq N_{R}(r_{n})$, so $(3.1)$ gives
    \begin{align*}
        1\geq F\left(\frac{k-R^{2}|\Omega|}{R|\partial\Omega|}\right)\geq& F\left(\frac{k-R^{2}|\Omega|}{R|\partial\Omega|}-\varepsilon\right)-\omega(\varepsilon)\\
        \geq& F\left(\frac{N_{R}(r_{n})-R^{2}|\Omega|}{R|\partial\Omega|}-\varepsilon\right)-\omega(\varepsilon)\\
        \geq& r_{n}-\omega(\varepsilon)>1-\varepsilon-\omega(\varepsilon),
    \end{align*}
    and the same bound holds again. Since $\varepsilon>0$ was arbitrary and $\omega(\varepsilon)\to 0$ as $\varepsilon\to 0$, this proves $(1)$.

    We now show that $(2)$ is equivalent to $(3)$. First, we show that $(2)$ implies $(3)$. For this, recall that $N_{R}(\lambda)$ is a monotone function in $\lambda$ and hence 
    \begin{align*}
        \lambda\mapsto \frac{N_{R}(\lambda)-R^{2}|\Omega|}{R|\partial\Omega|}
    \end{align*}
    is a monotone sequence of functions converging pointwise to $F^{-1}(\lambda)$. By Dini's Second Theorem \cite[Part~II, Problem~127]{polya1998problems}, this convergence is uniform on compact subsets of $(0,1)$. Let $0\le a \le b \le 1$ be such that $f'$ vanishes outside of $[a,b]$, then, 
    \begin{align*}
        \text{tr}\left(f\left(A_{R\Omega}\right)\right)=&\int_{0}^{1}f'(\lambda)N(\lambda)d\lambda\\
        =&|\Omega|f(1)R^{2}+|\partial\Omega|\int_{0}^{1}f'(\lambda)F^{-1}(\lambda)d\lambda R+o(R).
    \end{align*}
    Performing a variable substitution gives the result. 
    
    Finally, we show that $(3)$ implies $(2)$. For this, assume the same assumption on $\lambda$ and $\varepsilon$ and let $f^{+}$ and $f^{-}$ be $C^{1}[0,1]$ functions such that 
    \begin{itemize}
        \item[1.] $0\leq f^{-}\leq f^{+}\leq 1$
        \item[2.] $f^{+}=0$ on $[0,\lambda -\epsilon]$ and $f^{+}=1$ on $[\lambda,1]$
        \item[3.] $f^{-}=0$ on $[0,\lambda]$ and $f^{+}=1$ on $[\lambda+\epsilon,1]$
    \end{itemize}
    Then $f^+, f^-$ are supported in compact subset of $(0,1)$ with $f^+(1)=f^-(1)=1$. Notice that $N_R(\lambda) =\sum_k \chi_{(\lambda,1]}(\lambda_k(R\Omega))$,
    $$
    \tr (f^1(A_{R\Omega}))\leq N_R(\lambda)\leq \tr (f^1(A_{R\Omega})).
    $$
    Since $F^{-1}$ is decreasing, 
    \begin{align*}
        \int_{0}^{1}(f^{+})'(s)F^{-1}(s)ds\leq F^{-1}(\lambda-\varepsilon),\qquad \int_{0}^{1}(f^{-})'(s)F^{-1}(s)ds\geq F^{-1}(\lambda+\varepsilon).
    \end{align*}
    Apply (3) to $f^+$ and $f^-$ we obtain
    \begin{align*}
        |\Omega|R^{2}+|\partial\Omega|F^{-1}(\lambda+\varepsilon)R+o(R)\leq N_{R}(\lambda)\leq |\Omega|R^{2}+|\partial\Omega|F^{-1}(\lambda-\varepsilon)R+o(R).
    \end{align*}
    Dividing by $R|\partial\Omega|$, letting $R\to\infty$ and then $\varepsilon\to 0$, the result follows by continuity of $F^{-1}$.
\end{proof}
Using the above result, we can then obtain the qualitative profile convergence by obtaining a two-term or Strong Szeg\H{o} limit theorem \cite{guille79,szego1952certain,widom2006asymptotic}. In particular, Oldfield \cite{oldfield2015two} obtained a general two-term Szeg\H{o} limit theorem for anti-Wick operators, which when specialized to the time-frequency setting gives the following proposition. 
\begin{prop}[Oldfield {\cite{oldfield2015two}}]\label{prop:oldfield}
    Let $\Omega\subset\mathbb{R}^{2}$ be compact with $C^{2}$ boundary. Let $\delta\in (0,1)$. Then, as $R\to\infty$, 
    \begin{align*}
        N_{R}(\delta)=|\Omega|R^{2}+|\partial\Omega|\frac{\text{erfc}^{-1}(2\delta)}{\sqrt{2\pi}}R+o(R). 
    \end{align*}
\end{prop}
Applying Proposition \ref{prop:oldfield} and the implication $(2)\Rightarrow(1)$ of Theorem \ref{equivalent_to_conjecture} gives the proof of Theorem \ref{thm:intro-profile}. It should be mentioned here that while the results of \cite{oldfield2015two} are for $\Omega$ compact with $C^{2}$ boundary, Proposition \ref{prop:oldfield} actually holds in greater generality \cite{OldfieldDis2015}. The authors intend to present these results in a later version of this manuscript. We now proceed to profile convergence in the continuous symbol case.  

\section{Continuous Symbols}\label{sec:uniform}
Whereas the previous sections of this manuscript were concerned with time-frequency localization operators in the plane, in this section we will consider the more general Toeplitz operator. First, we require the notion of a continuous Parseval frame. 
\begin{definition}\label{def:CPF}
    Let $\mathcal{H}$ be a Hilbert space. We say that a collection of vectors $\{k_{x}\}_{x\in X}$ indexed over a measure space $(X,\mu)$ is a continuous Parseval frame for $\mathcal{H}$ if for each $f\in\mathcal{H}$,
    \begin{align*}
        \norm{f}^{2}=\int_{X}\left|\ip{f}{k_{x}}\right|^{2}d\mu(x). 
    \end{align*}
\end{definition}
Going forward, we will additionally assume that the vectors $k_{x}$ are normalized. Note that this does not cause difficulty with the definition, as one can take the measure to be $d\nu(x)=\norm{k_{x}}^{2}d\mu(x)$ and the normalized system is again a continuous Parseval frame. From this definition, we arrive at a definition for a Toeplitz operator. 
\begin{definition}\label{def:Toeplitz}
    Let $\mathcal{H}$ be a Hilbert space with normalized continuous Parseval frame $\{k_{x}\}$ indexed over a measure space $(X,\nu)$, and let $\sigma\in L^{\infty}(X)$. We call the operator weakly defined as 
    \begin{align*}
        T_{\sigma}f=\int_{X}\sigma(x)\ip{f}{k_{x}}k_{x}d\nu(x)
    \end{align*}
    a Toeplitz operator with symbol $\sigma$. 
\end{definition}
The boundedness and compactness of such operators is well known, see \cite{Z90,Z12} for example. Finally, one important quantity that will be used in the proof of the main result is the Berezin transform.
\begin{definition}\label{def:berezin_transform}
    Let $\sigma\in L^{\infty}(X)$ and let $T_{\sigma}:\mathcal{H}\to\mathcal{H}$ be the associated Toeplitz operator. The Berezin transform of $T_{\sigma}$ is the quantity 
    \begin{align*}
        \Tilde{\sigma}(x)=\ip{T_{\sigma}k_{x}}{k_{x}}=\int_{X}\sigma(y)\left|\ip{k_{x}}{k_{y}}\right|^{2}d\nu(y). 
    \end{align*}
\end{definition}

For this section, we will consider Toeplitz operators for the class of non-negative symbols for which
\begin{itemize}
    \item[1.] $\sigma\in L^{1}(X,\nu)\cap L^{\infty}(X,\nu)$,
    \item[2.] $\nu\left(\{\sigma=\lambda\}\right)=0$ for each $\lambda\in [0,\norm{\sigma}_{\infty})$,
    \item[3.] $\sigma^{*}$ is continuous on $[0,\infty)$, where $\sigma^{*}$ is the $\nu$-decreasing rearrangement of $\sigma$.
\end{itemize}
Note that this class does not include the indicator symbols considered in the previous sections, but may include continuous approximations of them. Like the previous sections, however, we will be interested in the behavior of the eigenvalues of these operators under some notion of dilation. First, we will develop several key estimates on the eigenvalues and then introduce our general notion of dilation. 

The methods used in this section were developed from those used to obtain Berezin-Li-Yau inequalities for Schr\"odinger operators \cite{frank1945schrodinger}. These methods, which use the Legendre transform to obtain estimates on the partial traces of Schr\"odinger operators, work well when the eigenvalues of the operator in question tend to infinity. In the case of compact operators, we can adapt this method with a slightly different transformation. This leads to our first definition. 
\begin{definition}\label{Skew}
    Let $f:\R\to\R$ be non-negative. We call the function $\mathcal{L}_{s}f:\R\to\R$ by 
    \begin{align*}
        \mathcal{L}_{s}f(u)=\inf_{\lambda\geq 0}\{f(\lambda)+\lambda u\}
    \end{align*}
    the Skew-Legendre transform of $f$. 
\end{definition}
Before proceeding along, we will use the following property of the skew-Legendre transform. 
\begin{lem}\label{lem:skew_legendre_integral}
    Let $f:\mathbb{R}\to\mathbb{R}$ be non-negative and non-increasing. Let 
    \begin{align*}
        F(\lambda)=\int_{0}^{\infty}\left(f(t)-\lambda\right)_{+}dt.
    \end{align*}
    Then for $s>0$
    \begin{align*}
        \mathcal{L}_{s}F(u)=\int_{0}^{u}f(t)dt. 
    \end{align*}
\end{lem}
\begin{proof}
    First, note that for any $\lambda,u>0$
    \begin{align*}
        \int_{0}^{u}f(t)dt=\int_{0}^{N}\left(f(t)-\lambda\right)+u\lambda\leq\int_{0}^{\infty}\left(f(t)-\lambda\right)_{+}dt+u\lambda.
    \end{align*}
    Taking an infimum over $\lambda>0$ gives 
    \begin{align*}
        \int_{0}^{u}f(t)dt\leq\mathcal{L}_{s}F(u). 
    \end{align*}
    For the other direction, let $\mu=f(u)$. Then, 
    \begin{align*}
        \mathcal{L}_{s}F(u)\leq& \int_{0}^{\infty}\left(f(t)-f(u)\right)_{+}dt+f(u)u\\
        =&\int_{0}^{u}\left(f(t)-f(u)\right)dt+f(u)u\\
        =&\int_{0}^{u}f(t)dt. 
    \end{align*}
\end{proof}
Now, using Lemma \ref{lem:skew_legendre_integral} and the classical Berezin-Lieb inequality \cite{BZ72}, we obtain the following partial trace estimate for Toeplitz operators. 
\begin{thm}\label{thm:partial_BL}
    Suppose $\sigma\in L^{1}(X,\nu)\cap L^{\infty}(X,\nu)$ is non-negative and satisfies Assumption 1. Then, 
    \begin{align*}
        \int_{0}^{N}\left(\Tilde{\sigma}\right)^{*}(t)dt\leq\sum_{n=1}^{N}\lambda_{n}(\sigma)\leq  \int_{0}^{N}\sigma^{*}(t)dt.
    \end{align*}
\end{thm}
\begin{proof}
    First, let $f_{\lambda}(x)=(x-\lambda)_{+}$. It is clear that $f_{\lambda}$ is convex. Applying the Berezin-Lieb inequality \cite{BZ71}, we obtain 
    \begin{align*}
        \int_{X}(\Tilde{\sigma}(x)-\lambda)_{+}d\nu(x)\leq\sum_{n=1}^{\infty}(\lambda_{n}(\sigma)-\lambda)_{+}\leq\int_{X}(\sigma(x)-\lambda)_{+}d\nu(x).
    \end{align*}
    Since $f_{\lambda}(x)$ is non-decreasing, we have the property of symmetric decreasing rearrangements: $\left(f_{\lambda}\circ \sigma\right)^{*}(t)=f_{\lambda}\circ \sigma^{*}(t)$. Applying the equidistributivity of decreasing rearrangements, we can write the above inequality as 
    \begin{align*}
        \int_{0}^{\infty}\left(\left(\Tilde{\sigma}\right)^{*}(t)-\lambda\right)_{+}dt\leq\int_{0}^{\infty}\left(\lambda_{t}(\sigma)-\lambda\right)_{+}dt\leq\int_{0}^{\infty}\left(\sigma^{*}(t)-\lambda\right)_{+}dt,
    \end{align*}
    where $\lambda_{t}(\sigma)$ is the function 
    \begin{align*}
        \lambda_{t}(\sigma)=\begin{cases}
            \lambda_{n}(\sigma) & n\leq t<n+1\\
            0 & \text{otherwise}.
        \end{cases}
    \end{align*}
    Now, adding $N\lambda$ to each side of the inequality, taking infimums, and applying Lemma \ref{lem:skew_legendre_integral} we obtain the result. 
\end{proof}
We now introduce the semi-classical setting of \cite{camperhardytype,camper2024semi}. We suppose now that we have a family of framed Hilbert spaces $\left(\mathcal{H}_{\alpha},\{k_{x}^{\alpha}\},\ip{\cdot}{\cdot}_{\alpha}\right)$, where the normalized continuous Parseval frames are indexed over a common locally-compact topological measure space $(X,\nu_{\alpha})$. We make the following assumptions about the frame elements and the measures $\nu_{\alpha}$:
\begin{itemize}
    \item \textbf{Assumption I:} The measures $\nu_{\alpha}$ are absolutely continuous with respect to $\alpha$, i.e. $d\nu_{\alpha}(x)=c(\alpha)d\nu(x)$, where $\nu$ is a Radon measure on $X$ and $c(\alpha)\to\infty$ as $\alpha\to\infty$.
    \item \textbf{Assumption II:} For every $x\in X$ and every neighborhood $N_{x}$ of $x$, 
    \begin{align*}
        \int_{N_{x}^{c}}\left|\ip{k_{x}^{\alpha}}{k_{y}^{\alpha}}_{\alpha}\right|^{2}d\nu_{\alpha}(x)\to 0
    \end{align*}
    as $\alpha\to\infty$. 
\end{itemize}
The second condition is more relevant; we call it the localization criterion. Assumption I can be relaxed by replacing Assumption II with an averaged version of this localization (see \cite{camperhardytype} for more). It was shown in \cite{camperhardytype,camper2024semi} that in the setting of time-frequency localization operators that this semi-classical setting reduces to dilations of the symbol when the window is instead dilated. 

In the presence of these assumptions, applying Theorem \ref{thm:partial_BL} for each $\mathcal{H}_{\alpha}$ where the decreasing rearrangements are with respect to the measure $\nu$ yields 
\begin{align*}
    \int_{0}^{N}\left(\Tilde{\sigma}^{\alpha}\right)(t/c(\alpha))dt\leq\sum_{n=1}^{N}\lambda_{n}^{\alpha}(\sigma)\leq\int_{0}^{N}\sigma^{*}(t/c(\alpha))dt. \tag{4.1}
\end{align*}
Our results going forward will be using the $(4.1)$ version of Theorem \ref{thm:partial_BL}. First, we have the following result concerning convergence properties of the Berezin transform.
\begin{lem}\label{lem:ber_dist_conv}
    Let $\sigma\in L^{1}(X,\nu)\cap L^{\infty}(X,\nu)$ be non-negative, and let $\Tilde{\sigma}^{\alpha}$ denote the semi-classical Berezin transform. Then for each $t>0$, $\nu(\Tilde{\sigma}^{\alpha},t)\to\nu(\sigma,t)$ as $\alpha\to\infty$. As a consequence of this $\left(\Tilde{\sigma}^{\alpha}\right)^{*}(t)\to \sigma^{*}(t)$ pointwise as $\alpha\to\infty$. 
\end{lem}
\begin{proof}
   We will first prove that for any continuous function $\psi:\mathbb{R}^{+}\to\mathbb{R}^{+}$ that 
   \begin{align*}
       \lim_{\alpha\to\infty}\int_{X}\Tilde{\sigma}^{\alpha}(x)\psi(\Tilde{\sigma}^{\alpha}(x))d\nu(x)=\int_{X}\sigma(x)\psi(\sigma(x))d\nu(x).
   \end{align*}
   Applying Lemma \ref{berbdd}, we have that 
   \begin{align*}
       \left|\Tilde{\sigma}^{\alpha}(x)\psi(\Tilde{\sigma}^{\alpha}(x))\right|\leq\norm{\psi}_{L^{\infty}[0,\norm{\sigma}_{\infty}]}\Tilde{\sigma}^{\alpha}(x),
   \end{align*}
   with the upper bound being an integrable family of functions. Thus, by \cite[Prop.~4.3]{camper2024semi} and the Dominated Convergence Theorem, we have the desired limit. We now proceed to the convergence of distributions. Let $\psi_{\lambda}(x)=\chi_{(\lambda,\norm{\sigma}_{\infty}]}(x)/x$ and let $\varepsilon>0$. Then there are continuous functions $\psi_{\lambda,\varepsilon}^{+}$ and $\psi_{\lambda,\varepsilon}^{-}$ such that 
   \begin{itemize}
       \item[1.] $0\leq\psi_{\lambda,\varepsilon}^{-}\leq\psi_{\lambda}\leq\psi_{\lambda,\varepsilon}^{+}\leq\frac{1}{\lambda}$.
       \item[2.] $\psi_{\lambda,\varepsilon}^{+}$ and $\psi_{\lambda,\varepsilon}^{-}$ coincide on the interval $[\lambda-\varepsilon,\lambda+\varepsilon]$. 
   \end{itemize}
   It is clear to see that 
   \begin{align*}
       \int_{X}\Tilde{\sigma}^{\alpha}\psi_{\lambda,\varepsilon}^{-}(x)d\nu(x)\leq\nu(\Tilde{\sigma}^{\alpha},\lambda)\leq\int_{X}\Tilde{\sigma}^{\alpha}(x)\psi_{\lambda,\varepsilon}^{+}(x)d\nu(x).
   \end{align*}
   Additionally, by the first part of this lemma
   \begin{align*}
       \int_{X}\Tilde{\sigma}^{\alpha}(x)\psi_{\lambda,\varepsilon}^{+}(x)d\nu(x)-\int_{X}\Tilde{\sigma}^{\alpha}\psi_{\lambda,\varepsilon}^{-}(x)d\nu(x)\to&\int_{X}\sigma(x)(\psi_{\lambda,\varepsilon}^{+}-\psi_{\lambda,\varepsilon}^{-}(x))d\nu(x)\\
       \leq&\frac{1}{\lambda}\nu\left(\{\lambda-\varepsilon\leq\sigma\leq\lambda+\varepsilon\}\right).
   \end{align*}
   Letting $\varepsilon\to 0$ we see that by our Assumption I that $\lim_{\alpha\to\infty}\nu(\Tilde{\sigma}^{\alpha},\lambda)$ exists, and is clearly equal to $\nu(\sigma,\lambda)$. We now proceed to convergence of the decreasing rearrangements. Let $t\geq 0$ and let $\varepsilon>0$. Then
   \begin{align*}
       \nu\left(\{\sigma>\sigma^{*}(t)-\varepsilon\}\right)>t.
   \end{align*}
   Since $s\mapsto\nu(\{\sigma>s\})$ is continuous, we can find a $t_{0}>0$ with $\sigma^{*}(t)-\varepsilon<t_{0}<\sigma^{*}(t)$ such that $\nu(\{\sigma>t_{0}\})>t$. By the first portion of this proof, we have that $\nu\left(\{\Tilde{\sigma}^{\alpha}>t_{0}\}\right)\to\nu\left(\{\sigma>t_{0}\}\right)>t$. Hence, for $\alpha>0$ sufficiently large $\nu\left(\{\Tilde{\sigma}^{\alpha}>t_{0}\}\right)>t$. However, this implies that 
   \begin{align*}
       \left(\Tilde{\sigma}^{\alpha}\right)^{*}(t)\geq t_{0}>\sigma^{*}(t)-\varepsilon.
   \end{align*}
   Taking a limit infimum as $\alpha\to\infty$, we obtain that
   \begin{align*}
       \liminf_{\alpha\to\infty}\left(\Tilde{\sigma}^{\alpha}\right)^{*}(t)\geq \sigma^{*}(t)-\varepsilon.
   \end{align*}
   Letting $\varepsilon\to 0$ gives one direction. The other direction is similar. 
\end{proof}
Using Theorem \ref{thm:partial_BL}, we obtain bounds on individual eigenvalues. 
\begin{lem}\label{lem:eigen_bound}
    For any $k,m\in\mathbb{N}$, 
    \begin{align*}
        \sigma^{*}\left(\frac{k+m}{c(\alpha)}\right)-\frac{c(\alpha)\norm{\Tilde{\sigma}^{\alpha}-\sigma}_{1}}{m}\leq\lambda_{k}^{\alpha}(\sigma)\leq\sigma^{*}\left(\frac{k-m}{c(\alpha)}\right)+\frac{c(\alpha)\norm{\Tilde{\sigma}^{\alpha}-\sigma}_{1}}{m}.
    \end{align*}
\end{lem}
\begin{proof}
    First, applying the substitution $u=t/c(\alpha)$ on $(4.1)$ gives
    \begin{align*}
        c(\alpha)\int_{0}^{N/c(\alpha)}\left(\Tilde{\sigma}^{\alpha}\right)^{*}(t)dt\leq\sum_{k=1}^{N}\lambda_{k}^{\alpha}(\sigma)\leq c(\alpha)\int_{0}^{N/c(\alpha)}\sigma^{*}(t)dt.
    \end{align*}
    Now, by the contractivity of decreasing rearrangements, we have that for any $s>0$
    \begin{align*}
        \left|\int_{0}^{s}\left(\Tilde{\sigma}^{\alpha}\right)^{*}(t)dt-\int_{0}^{s}\sigma^{*}(t)dt\right|\leq\norm{\left(\Tilde{\sigma}^{\alpha}\right)^{*}-\sigma^{*}}_{1}\leq\norm{\Tilde{\sigma}^{\alpha}-\sigma}_{1}. 
    \end{align*}
    Combining this with the above, we have that 
    \begin{align*}
        c(\alpha)\left(\int_{0}^{N/c(\alpha)}\sigma^{*}(t)dt-\norm{\Tilde{\sigma}^{\alpha}-\sigma}_{1}\right)\leq\sum_{k=1}^{N}\lambda_{k}^{\alpha}(\sigma)\leq c(\alpha)\int_{0}^{N/c(\alpha)}\sigma^{*}(t)dt.
    \end{align*}
    Fix $k,m\in\mathbb{N}$. Since the sequence $\{\lambda_{n}^{\alpha}(\sigma)\}$ is non-increasing, we have that
    \begin{align*}
        m\lambda_{k}^{\alpha}(\sigma)\geq&\sum_{n=k+1}^{k+m}\lambda_{n}^{\alpha}(\sigma)=\sum_{n=1}^{k+m}\lambda_{n}^{\alpha}(\sigma)-\sum_{n=1}^{k}\lambda_{n}^{\alpha}(\sigma)\\
        \geq&c(\alpha)\int_{0}^{(k+m)/c(\alpha)}\sigma^{*}(t)dt-c(\alpha)\int_{0}^{k}\sigma^{*}(t)dt-c(\alpha)\norm{\Tilde{\sigma}^{\alpha}-\sigma}_{1}\\
        =&c(\alpha)\int_{k/c(\alpha)}^{(k+m)/c(\alpha)}\sigma^{*}(t)dt-c(\alpha)\norm{\Tilde{\sigma}^{\alpha}-\sigma}_{1}\\
        \geq&m\sigma^{*}\left(\frac{k+m}{c(\alpha)}\right)-c(\alpha)\norm{\Tilde{\sigma}^{\alpha}-\sigma}_{1},
    \end{align*}
    which establishes the lower bound. The upper bound follows similarly. 
\end{proof}
Before proceeding onto the proof of the main theorem of this section, we need to recall some properties of the semi-classical Berezin transform. 
\begin{lem}\label{berbdd}
     The semi-classical Berezin transform $\sim^{\alpha}:L^{p}(X,\nu)\to L^{p}(X,\nu)$ for $1\leq p\leq\infty$ is bounded uniformly in $\alpha$.
\end{lem}
\begin{proof}
    First, note that 
    \begin{align*}
        \norm{\Tilde{\sigma}^{\alpha}}_{L^{1}}=\int_{X}|\Tilde{\sigma}^{\alpha}(x)d\nu(x)\leq\int_{X}\int_{X}|\sigma(y)|\left|\ip{k_{x}^{\alpha}}{k_{y}^{\alpha}}\right|^{2}d\nu_{\alpha}(y)d\nu(x)=\norm{\sigma}_{L^{1}},
    \end{align*}
    by an application of Fubini's theorem. Similarly, 
    \begin{align*}
        \norm{\Tilde{\sigma}^{\alpha}}_{L^{\infty}}\leq\sup_{x\in X}\int_{X}|\sigma(y)|\left|\ip{k_{x}^{\alpha}}{k_{y}^{\alpha}}\right|^{2}d\nu_{\alpha}(y)\leq\norm{\sigma}_{L^{\infty}}. 
    \end{align*}
    Hence the Berezin transform satisfies $\norm{\Tilde{\cdot}^{\alpha}}_{L^{1}\to L^{1}}=\norm{\Tilde{\cdot}^{\alpha}}_{L^{\infty}\to L^{\infty}}=1$. An application of the Riesz-Thorin Interpolation Theorem \cite{lax2014functional} gives the result and the uniform constant for arbitrary $p$. 
\end{proof}
A key feature of this setting is the convergence of the Berezin transform, which we give below. 
\begin{lem}\label{lem:ber_conv}
    Let $\sigma\in L^{1}(X,\nu)\cap L^{\infty}(X,\nu)$. Then $\Tilde{\sigma}^{\alpha}\to\sigma$ in $L^{1}(X,\nu)$ as $\alpha\to\infty$. 
\end{lem}
\begin{proof}
    Let $\varepsilon>0$. Suppose that $\sigma\in C_{c}(X)$, and let $x\in X$. Then there is a neighborhood $N_{x}$ such that $|\sigma(y)-\sigma(x)|<\varepsilon/(2\norm{\sigma}_{\infty})$ for $y\in N_{x}$. Furthermore, 
    \begin{align*}
        \left|\Tilde{\sigma}^{\alpha}(x)-\sigma(x)\right|\leq\int_{N_{x}}+\int_{N_{x}^{c}}|\sigma(y)-\sigma(x)|\left|\ip{k_{x}^{\alpha}}{k_{y}^{\alpha}}\right|^{2}d\nu_{\alpha}(y). 
    \end{align*}
    The first portion of the integral is bounded by $\varepsilon$. The second portion follows by Assumption II. Hence, we have pointwise convergence for $C_{c}(X)$ symbols. From this, note that 
    \begin{align*}
        |\Tilde{\sigma}^{\alpha}(x)-\sigma(x)|\leq|\Tilde{\sigma}^{\alpha}(x)|+|\sigma(x)|\leq \widetilde{|\sigma|}^{\alpha}(x)+|\sigma(x)|=:g_{\alpha}(x).
    \end{align*}
    Clearly, $g_{\alpha}\in L^{1}(X,\nu)$, $g_{\alpha}\to 2|\sigma(x)|\in L^{1}(X,\nu)$ pointwise as $\alpha\to\infty$, and $\norm{g_{\alpha}}_{1}=\norm{2\sigma}_{1}$. Furthermore, by the first part of this proof, $|\Tilde{\sigma}^{\alpha}(x)-\sigma(x)|\to 0$ pointwise as $\alpha\to\infty$. Thus, the Dominated Convergence Theorem gives the result for $C_{c}(X)$ symbols. Using density of $C_{c}(X)$ functions in $L^{1}(X,\nu)$ and applying Lemma \ref{lem:ber_conv} gives the result. 
\end{proof}
Finally, we have our main result. 
\begin{thm}
    Suppose $\sigma\in L^{1}(X,\nu)\cap L^{\infty}(X,\nu)$ is non-negative, and its $\nu$-decreasing rearrangement $\sigma^{*}$ is continuous on $[0,\infty)$. Let $\{\lambda_{k}^{\alpha}(\sigma)\}$ denote the eigenvalues of the Toeplitz operators $T_{\sigma}^{\alpha}:\mathcal{H}_{\alpha}\to\mathcal{H}_{\alpha}$, ordered in a non-increasing fashion. Then, 
    \begin{align*}
        \sup_{k\geq 1}\left|\lambda_{k}^{\alpha}(\sigma)-\sigma^{*}\left(\frac{k}{c(\alpha)}\right)\right|\to 0
    \end{align*}
    as $\alpha\to\infty$. Moreover, for each $s\in [0,\infty)$ and $k=k(\alpha)$ with $k(\alpha)/c(\alpha)\to s$ as $\alpha\to\infty$, $\lambda_{k(\alpha)}^{\alpha}(\sigma)\to\sigma^{*}(s)$. 
\end{thm}
\begin{proof}
    First, let $m=\lceil c(\alpha)\sqrt{\norm{\Tilde{\sigma}^{\alpha}-\sigma}_{1}}\rceil$ in Lemma \ref{lem:eigen_bound}. Then, 
    \begin{align*}
        \frac{c(\alpha)\norm{\Tilde{\sigma}^{\alpha}-\sigma}_{1}}{m}\leq \sqrt{\norm{\Tilde{\sigma}^{\alpha}-\sigma}_{1}}.
    \end{align*}
    Using the new upper bound from Lemma \ref{lem:eigen_bound}, we have that 
    \begin{align*}
        \lambda_{k}^{\alpha}(\sigma)-\sigma^{*}\left(\frac{k}{c(\alpha)}\right)\leq\left(\sigma^{*}\left(\frac{k-m}{c(\alpha)}\right)-\sigma^{*}\left(\frac{k}{c(\alpha)}\right)\right)+\sqrt{\norm{\Tilde{\sigma}^{\alpha}-\sigma}_{1}}.
    \end{align*}
    Note that  $\sigma^{*}(t)\to 0$ as $t\to\infty$, and $\sigma^{*}(t)\to \norm{\sigma}_{\infty}$ as $t\to 0^{+}$. Thus, since $\sigma^{*}$ is continuous and satisfies these limits, it must be uniformly continuous. Let $\omega$ denote its modulus of continuity. Thus, we obtain 
    \begin{align*}
        \lambda_{k}^{\alpha}(\sigma)-\sigma^{*}\left(\frac{k}{c(\alpha)}\right)\leq \omega\left(\frac{m}{c(\alpha)}\right)+\sqrt{\norm{\Tilde{\sigma}^{\alpha}-\sigma}_{1}}.
    \end{align*}
    Similarly, using the lower bound from Lemma \ref{lem:eigen_bound}, we obtain
    \begin{align*}
        \lambda_{k}^{\alpha}(\sigma)-\sigma^{*}\left(\frac{k}{c(\alpha)}\right)\geq&\sigma^{*}\left(\frac{k+m}{c(\alpha)}\right)-\sigma^{*}\left(\frac{k}{c(\alpha)}\right)-\sqrt{\norm{\Tilde{\sigma}^{\alpha}-\sigma}_{1}}\\
        \geq&-\omega\left(\frac{m}{c(\alpha)}\right)-\sqrt{\norm{\Tilde{\sigma}^{\alpha}-\sigma}_{1}}\\
        =&-\left(\omega\left(\frac{m}{c(\alpha)}\right)+\sqrt{\norm{\Tilde{\sigma}^{\alpha}-\sigma}_{1}}\right).
    \end{align*}
    Combining, we obtain that 
    \begin{align*}
        \left| \lambda_{k}^{\alpha}(\sigma)-\sigma^{*}\left(\frac{k}{c(\alpha)}\right)\right|\leq\omega\left(\frac{m}{c(\alpha)}\right)+\sqrt{\norm{\Tilde{\sigma}^{\alpha}-\sigma}_{1}}. 
    \end{align*}
    Taking a supremum over $k\in\mathbb{N}$, and taking a limit as $\alpha\to\infty$ gives the result. Finally, letting $k=k(\alpha)$ be as in the statement of this theorem, we see that 
    \begin{align*}
        \left|\lambda_{k}^{\alpha}-\sigma^{*}(s)\right|\leq\left|\sigma^{*}(s)-\sigma^{*}\left(\frac{k(\alpha)}{c(\alpha)}\right)\right|+\omega\left(\frac{m}{c(\alpha)}\right)+\sqrt{\norm{\Tilde{\sigma}^{\alpha}-\sigma}_{1}},
    \end{align*}
    which converges to zero as $\alpha\to\infty$ by continuity of $\sigma^{*}$ and with $m$ as before. 
\end{proof}
\bibliographystyle{plain}
\bibliography{refs}
\end{document}